\documentclass[11pt]{article}

\usepackage[margin=2.5cm]{geometry}
\usepackage{amsmath,amssymb,amsthm}
\usepackage{mathtools}
\usepackage{enumitem}
\usepackage{lineno}
\usepackage{graphicx,booktabs}
\usepackage[colorlinks=true,citecolor=blue,linkcolor=red]{hyperref}
\usepackage{orcidlink}
\usepackage{fancyhdr}

\usepackage{comment}
\usepackage{booktabs}
\usepackage{multirow}
\usepackage[table]{xcolor}

\numberwithin{equation}{section}
\newtheorem{theorem}{Theorem}[section]
\newtheorem{proposition}[theorem]{Proposition}
\newtheorem{lemma}[theorem]{Lemma}
\theoremstyle{remark}
\newtheorem{remark}[theorem]{Remark}

\newcommand{\R}{\mathbb{R}}
\newcommand{\J}{\mathcal{J}}
\newcommand{\Jmin}{\mathcal{J}_{\min}}
\newcommand{\Lop}{\mathcal{L}}
\newcommand{\wto}{\rightharpoonup}
\newcommand{\wsto}{\overset{*}{\rightharpoonup}}
\newcommand{\dd}{\,\mathrm{d}t}

\title{Data-driven evolution problems  {in continuous time} with finitely many degrees of freedom: existence, relaxation, and  {$\Gamma$-convergence}}
\author{Anna Oleynik\,\orcidlink{0000-0002-8007-3036} \and Cristian G. Gebhardt\,\orcidlink{0000-0003-0942-5526} {\thanks{Corresponding author. E-mail: \texttt{cristian.gebhardt@uib.no}}}}
\date{\small Geophysical Institute and Bergen Offshore Wind Centre (BOW),\\
University of Bergen,  {All\'egaten 70,} 5007 Bergen, Norway}

\newcommand{\runningtitle}{ {Data-driven evolution problems in continuous time}}
\begin{document}
\maketitle

\begin{abstract}
 We propose and analyze a continuous-time formulation of data-driven dynamics for systems of arbitrary order $k\ge1$ with finitely many degrees of freedom. The time-derivative terms are linear with constant coefficients, the constitutive behavior of each element is given by a finite set of strain--stress pairs, and time-dependent selections choose the data points. The resulting nonsmooth and nonconvex optimization problem is posed in the stresses and selections only, which determine the configuration. We show that the problem may fail to attain its infimum and restore existence in two ways: by admitting mixtures of data points, which preserves the infimum, and by constraining switching through the $L^1$ translation modulus of the selections. As the switching budget grows and the data become dense, the problems reduced to the stress $\Gamma$-converge, weakly in $L^2$, to the problem with the data distance convexified in the stress only; minima converge and cluster points of minimizers minimize the limit problem. Piecewise constant discretizations of binary and relaxed selections are variationally consistent. For data converging to the graph of a continuous constitutive law, minimizing stresses converge strongly to the stress of the classical solution, provided it exists, is unique, and its strains remain in the constitutive domains.
\end{abstract}



\section{Introduction}\label{sec:intro}

Data-driven computational mechanics replaces the constitutive law of a material by a set of
experimental or synthetic data and seeks, among the states that satisfy the conservation laws,
the one closest to the data. The data carry the full, in general nonlinear, material  {behavior},
so that data-driven problems are nonlinear and nonsmooth even when the balance laws are linear, and no
empirical material model, with the loss of information that its construction entails, is needed. We describe next some of
the contributions that are most relevant to the present work.

The first contribution we refer to is the one by Kirchdoerfer and Ortiz~\cite{KirchdoerferOrtiz2016},
which introduces the data-driven formulation for truss structures and solves the resulting
discrete--continuous problem by alternating between the projection onto the data and the
projection onto the states that satisfy compatibility and equilibrium. Conti, M\"uller and
Ortiz~\cite{ContiMullerOrtiz2018} place this formulation in a functional-analytic framework and
analyze the existence of solutions, the relaxation of the problem and the convergence of the
solutions as the data approach a material set; later on, the same authors establish existence in
finite elasticity~\cite{ContiMullerOrtiz2020}.  R\"oger and Schweizer~\cite{RogerSchweizer2020} analyze the relaxation of a data-driven problem whose data contain a single outlier. Kanno~\cite{Kanno2019} casts the discretized problem as a
mixed-integer quadratic program and solves it to global optimality, which provides benchmarks for
heuristic solvers. In one dimension, Gebhardt et al.~\cite{GebhardtLangeSteinbach2025} prove the global
solvability of the discrete--continuous quadratic programs arising from finite element
discretizations and propose an initialization of an alternating direction method that is globally
optimal in certain symmetric cases. Besides these direct approaches, inverse approaches reconstruct a
constitutive manifold from the data, and hybrid formulations combine both, e.g., the
approximate nonlinear optimization problem of~\cite{GebhardtSchillingerSteinbachRolfes2020}, which relies on
local reconstructions of the manifold and allows for implicitly defined  {strain--stress} relations and kinematic constraints.

The extension to dynamics is less developed. In~\cite{KirchdoerferOrtiz2018}, Kirchdoerfer and Ortiz
extend their solvers to dynamics by means of the Newmark scheme, so that a static data-driven
problem is solved at every time step, initialized with the solution of the previous one.  {Eggersmann et al.~\cite{Eggersmann2019} extend the data-driven paradigm to inelastic, history-dependent materials, and Poelstra et al.~\cite{PoelstraBartelSchweizer2023} propose a data-driven framework for evolutionary problems in solid mechanics.}
Gebhardt et al.~\cite{GebhardtSteinbachSchillingerRolfes2020} formulate time-discrete exact and approximate
nonlinear optimization problems based on a discrete balance equation inspired by variational
integrators and apply them to geometrically exact beams. Roccia et al.~\cite{RocciaLindGebhardt2026}
develop step-by-step data-driven solvers for nonlinear structural dynamics and show that they
capture bifurcations, limit cycle oscillations, chaos and synchronization, and the same
strategy, with an alternating direction method, is used for electrical circuits in~\cite{GebhardtRocciaBossio2025},
including enriched, degraded and noisy data sets. In contrast with these time-discrete approaches, Bulin et
al.~\cite{Bulin2023} formulate data-driven molecular dynamics in continuous time as an optimal
control problem, derive a data-driven Verlet algorithm, and study the convergence with respect to
the data. In continuous time, however, the selection of data points becomes a function of time
that may switch arbitrarily often, and the question whether the resulting problem has solutions,
and what its solutions converge to as the data become dense or the time step vanishes, has, to
our knowledge, not been addressed.  {This question matters beyond existence: the continuous-time problem is the object that time-stepping schemes approximate, so its existence theory and its variational limits determine what discrete solutions can converge to as the time step vanishes.}

This difficulty is well known in optimal control. Problems whose controls take values in a finite set
generally lack minimizers, since minimizing sequences may oscillate ever faster; their
weak limits are described by relaxed or chattering controls, which take values in the convex
hull of the admissible set~\cite{Warga1972,Gamkrelidze1978,EkelandTemam1976}. In mixed-integer
optimal control, the same phenomenon underlies the approximation of relaxed solutions by
integer ones~\cite{SagerBockDiehl2012}, and constraints or penalties on the total variation of the
integer controls are used to limit the switching~\cite{SagerZeile2021,LeyfferManns2022}. In data-driven
dynamics, the data selection plays the role of an integer control, and the dynamics play the
role of a compact operator that smooths the stresses into strains. The appropriate notion of
convergence for the resulting family of problems is $\Gamma$-convergence~\cite{DalMaso1993,Braides2002},
which has also been used for time discretizations of Lagrangian dynamics~\cite{MullerOrtiz2004}.

In this work, we consider systems of arbitrary order $k\ge1$
with finitely many degrees of freedom, including first-order
(dissipative) and second-order (inertial) dynamics, whose
terms involving time derivatives are linear with constant
coefficients and whose constitutive  {behavior} is represented
by finite data sets. The material nonlinearity is thus of
zeroth order and enters through the data, giving rise to
a nonlinear, nonsmooth and nonconvex optimization problem.
This framework accommodates systems such as the Duffing
oscillator, which can exhibit nonlinear phenomena including
amplitude-dependent frequencies, jumps in the frequency
response and snap-through.
Since the configuration is determined by the stresses,
the problem is posed in the stresses and the selection of data points only. The main
contributions are the following:
\begin{itemize}
\item a reduced formulation in the stresses and the  {selections},
with minimal regularity assumptions on the stress-free response,
and an example showing that the problem may fail to have solutions;

\item two ways to restore existence:  {relaxing the original problem by admitting mixtures of data
points while preserving the infimum, and restricting the switching
of binary  {selections}, possibly increasing the infimum};

\item the $\Gamma$-convergence of the switching-constrained
and relaxed problems to the problem with the distance to
the data convexified in the stress direction only, as the
data become dense and, in the switching-constrained problem,
the switching budget grows;

\item piecewise constant discretizations of binary and relaxed  {selections} and their variational consistency, established through $\Gamma$-convergence as the time partition is refined and the data become dense;

\item strong convergence of minimizing stresses to the stress of the classical solution for data converging to the graph of a continuous constitutive law, under the stated uniqueness and strain-domain assumptions.
\end{itemize}

The analysis requires the leading coefficient of the dynamics to be
invertible, which makes the strain map $\sigma\mapsto {\mathsf E}(\sigma)$ affine with a compact linear part, so that no monotonicity or convexity of the
 {data} is needed {. Static} problems ($k=0$), massless degrees of freedom and continua, in which the
strains may converge only weakly and must be expected to be relaxed as well, are outside the scope of this work.

The rest of the article is organized as follows. Section~\ref{sec:prelim} introduces the sets of  {selections} and their topological properties,
Section~\ref{sec:formulation} the reduced problem and the non-existence of solutions, and Sections~\ref{sec:relaxed} and~\ref{sec:switching_constraint} the two approaches to restoring existence.
Section~\ref{sec:Gamma} studies the limits of large switching bounds and dense data, as well as the variational convergence of problems with partitioned selections. Section~\ref{sec:summary} summarizes the results.

\section{Preliminaries}\label{sec:prelim}

In this section, given a finite set $D=\{x_1,\ldots,x_N\},$ $N \geq 2,$ and a time interval $(0,T),$ $T>0,$ we introduce the corresponding sets of time-dependent selection variables: binary selections of points in $D$, their mixtures, and binary selections with a bound on their switching. We state their topological properties, summarized in Table~\ref{tab:selector-compactness}. The extension to selections from several finite sets is treated in Remark~\ref{rem:elements}.

For $m\ge1$, let $\Delta_m:=\{\vartheta\in\R^m:\vartheta_i\ge0,\ \sum_i\vartheta_i=1\}$ be the simplex, with vertices the unit vectors
$\delta_1,\dots,\delta_m$, and let
\[
\begin{aligned}
  \Theta^\Delta&:=\bigl\{\theta:(0,T)\to\Delta_N\ \text{measurable}\bigr\},\\
  \Theta^{0,1}&:=\bigl\{\theta\in\Theta^\Delta:\ \theta(t)\in\{\delta_1,\dots,\delta_N\}\text{ for a.e.\ }t\bigr\},
\end{aligned}
\]
considered with the strong topology of $L^1$ and the weak-$*$ topology of $L^\infty$.
The assumption $N\geq2$ ensures that there are at least
two distinct points in $D$ to select from. For $N=1$,
all selection sets  {considered here} are singletons and hence compact
in both topologies. Thus, the statements (a) and (c) in Lemma~\ref{lem:compactTheta} below remain valid, while (b) does not apply.

Functions in $\Theta^{0,1}$ represent binary selections, whereas those in $\Theta^\Delta$ also admit mixtures. 
 Writing $\theta=(\theta_1,\ldots,\theta_N)$, we use the norm $|\theta|:=\sum_i|\theta_i|$. Since $\theta_i\ge0$ and $\sum_i\theta_i=1$, we have
$0\le\theta_i\le1$ and $|\theta(t)|=1$ for a.e.\ $t$, so both $\Theta^{0,1}$ and $\Theta^\Delta$ are bounded in $L^\infty$. 
If a binary selection switches exactly once in $(t,t+\tau]$, from $\delta_i$ to $\delta_j$ with $i\ne j$, then $|\theta(t+\tau)-\theta(t)|=2$.
Fix a nondecreasing modulus $\omega:(0,T)\to(0,\infty)$ with
\begin{equation}\label{eq:omega}
  \lim_{\tau\to0}\omega(\tau)=0,\qquad c_\omega:=\inf_{0<\tau<T}\frac{\omega(\tau)}{\tau}>0 {,}
\end{equation}
and define the translation integral of $\theta$ by
\begin{equation} \label{eq:I(h)}
I_\theta(\tau):=\int_0^{T-\tau}|\theta(t+\tau)-\theta(t)|\dd, \quad 0<\tau<T.
\end{equation}
Then for $M>0$ we define the set of binary selections with a prescribed bound on their translations by
\[
\Theta_M^{0,1}:=
\left\{\theta\in\Theta^{0,1}:
I_\theta(\tau)\le M\omega(\tau)
\text{ for all }\tau\in(0,T)\right\}.
\]
Since $c_\omega>0$, a selection with  {$\nu$} switches in total belongs to $\Theta^{0,1}_M$ for $M\ge2 {\nu}/c_\omega$: each switch contributes at most $2\tau$ to $I_\theta(\tau)$ {,} so that $I_\theta(\tau)\le 2 {\nu}\tau\le(2 {\nu}/c_\omega)\omega(\tau) \le M\omega(\tau)$.

\begin{lemma}[Closedness, relative compactness and compactness]\label{lem:compactTheta}
\leavevmode
\begin{enumerate}
\item[(a)] The selection sets $\Theta^{0,1}$ and $\Theta^\Delta$ are closed in the strong topology of $L^1$, $\Theta^\Delta$ is closed and compact in the weak-$*$ topology of $L^\infty$, so $\Theta^{0,1}\subset\Theta^\Delta$ is relatively compact there, and the
  weak-$*$ closure of $\Theta^{0,1}$ is $\Theta^\Delta$.
\item[(b)] $\Theta^{0,1}$ is not weak-$*$ closed, and $\Theta^{0,1}$ and $\Theta^\Delta$ are not relatively compact in the strong topology of $L^1$.
\item[(c)] $\Theta^{0,1}_M$ is compact in the strong topology of $L^1$ and in the weak-$*$ topology of $L^\infty$.
\end{enumerate}
\end{lemma}

\begin{proof}
Since the selection sets are bounded in $L^\infty$ by $1$ in every component and $L^1$ is separable, the weak-$*$ topology of $L^\infty$ is metrizable on these bounded sets. Thus, closures and compactness may be handled with sequences in either topology.

\noindent
\textbf{(a)} Let $V$ be either the set of vertices, $\{\delta_1,\dots,\delta_N\}$, or the set of mixtures, $\Delta_N$; both are closed. The distance $x\mapsto\operatorname{dist}(x,V)$ in the norm $|\cdot|$ is $1$-Lipschitz. If $\theta_n$ takes values in $V$ and $\theta_n\to\theta$ in $L^1$, then
$\int_0^T\operatorname{dist}(\theta(t),V)\dd\le\|\theta-\theta_n\|_{L^1}\to0$, so $\operatorname{dist}(\theta(t),V)=0$ and, $V$ being closed, $\theta(t)\in V$ for a.e.\ $t$. Hence $\Theta^{0,1}$ and $\Theta^\Delta$ are closed in $L^1$. 

Let $\theta_n\in\Theta^\Delta$ and $\theta_n\wsto\theta$ in $L^\infty$. For every nonnegative $\psi\in L^1(0,T)$,
\[
  \int_0^T\theta_i\psi\dd=\lim_n\int_0^T\theta_{n,i}\psi\dd\ge0,
\]
since $\theta_{n,i}\ge0$; hence $\theta_i\ge0$ a.e. Likewise, for every $\psi\in L^1(0,T)$,
\[
  \int_0^T\Bigl(\sum_i\theta_i-1\Bigr)\psi\dd=\lim_n\int_0^T\Bigl(\sum_i\theta_{n,i}-1\Bigr)\psi\dd=0,
\]
hence $\sum_i\theta_i=1$ a.e. Thus $\theta(t)\in\Delta_N$ a.e., i.e., $\theta\in\Theta^\Delta$ and $\Theta^\Delta$ is weak-$*$ closed.
Moreover,  it is also   weak-$*$ compact as a closed subset of the ball of $L^\infty$ of radius $1$ in each component, by the Banach--Alaoglu theorem.

Next, we show that the weak-$*$ closure of $\Theta^{0,1}$ is $\Theta^\Delta$. Since $\Theta^{0,1}\subset\Theta^\Delta$ and $\Theta^\Delta$ is weak-$*$ closed, the closure is contained in $\Theta^\Delta$. Conversely, let $\theta\in\Theta^\Delta$. Split $(0,T)$ into $n$ cells  {$I_\ell,$ $\ell=1,\ldots,n,$} of length $T/n$, and let
\[
  \lambda^{( {\ell})}_{i}:=\frac nT\int_{I_{ {\ell}}}\theta_i\dd,\qquad \lambda^{( {\ell})}_{i}\ge0,\quad\sum_i\lambda^{( {\ell})}_i=1,
\]
be the averages of $\theta$ over $I_{ {\ell}}$. Divide $I_{ {\ell}}$ into consecutive subintervals of lengths $\lambda^{( {\ell})}_i\,T/n$, $i=1,\dots,N$, and let $\theta_{n}=\delta_i$ on the $i$-th one. Then $\theta_{n}\in\Theta^{0,1}$ and its integral over every cell agrees with that of $\theta$,
\[
  \int_{I_{ {\ell}}}\theta_{n,i}\dd=\lambda^{( {\ell})}_i\frac Tn=\int_{I_{ {\ell}}}\theta_i\dd,
\]
so that $\int_0^T(\theta_{n,i}-\theta_i)\psi_n\dd=0$ for every $\psi_n$ that is constant on each cell. Given $\psi\in L^1(0,T)$, choose such $\psi_n$ with $\|\psi-\psi_n\|_{L^1}\to0$ (e.g., the cell averages of $\psi$). Then
\[
  \Bigl|\int_0^T(\theta_{n,i}-\theta_i)\psi\dd\Bigr|=\Bigl|\int_0^T(\theta_{n,i}-\theta_i)(\psi-\psi_n)\dd\Bigr|\le\|\psi-\psi_n\|_{L^1}\to0,
\]
since $|\theta_{n,i}-\theta_i|\le1$, i.e., $\theta_{n}\wsto\theta$. 
Hence the weak-$*$ closure of $\Theta^{0,1}$ is $\Theta^\Delta$, which is weak-$*$ compact, so $\Theta^{0,1}$ is relatively compact in the weak-$*$ topology.

\noindent
\textbf{(b)} Since $N\ge2$, we have $\Theta^{0,1}\subsetneq\Theta^\Delta$. By (a), the weak-$*$ closure of $\Theta^{0,1}$
is $\Theta^\Delta$, so $\Theta^{0,1}$ is not weak-$*$ closed.

Next, we observe that, on uniformly bounded subsets of
$L^\infty$, strong $L^1$ convergence implies weak-$*$
convergence in $L^\infty$. Indeed, if
$\theta_n\to\theta$ in $L^1$ and
$\|\theta_n\|_{L^\infty}\le C$, then
$\|\theta\|_{L^\infty}\le C$ (by an a.e.\ convergent
subsequence). For $\psi\in L^1(0,T; \R^N)$ and
$\psi_K:=\psi\,1_{\{|\psi|\le K\}}$, we have
\[
\Bigl|\int_0^T(\theta_n-\theta)^\top \psi\dd\Bigr|
\le K\|\theta_n-\theta\|_{L^1}
+2C\|\psi-\psi_K\|_{L^1},
\]
and letting first $n\to\infty$ and then $K\to\infty$ gives $\int(\theta_n-\theta)^\top\psi\to0$.

Now choose $\theta\in\Theta^\Delta\setminus\Theta^{0,1}$.
By the construction in (a), there exists a sequence $\theta_n\in\Theta^{0,1}$ such that $\theta_n\wsto\theta$ in $L^\infty$.
Suppose that a subsequence converges strongly in $L^1$ to some $\bar\theta$ {, which belongs to $\Theta^{0,1}$ by the closedness of $\Theta^{0,1}$ in $L^1$}  {(see (a))}.
By the preceding observation, this subsequence would also converge weakly-$*$ to $\bar\theta$,  {so that $\bar\theta=\theta\notin\Theta^{0,1}$,} a contradiction.
Thus neither $\Theta^{0,1}$ nor $\Theta^\Delta$ is relatively compact in $L^1$.

\noindent
\textbf{(c)} For $0<\tau<T$ and $\theta\in\Theta_M^{0,1}$,
define the moving average
\[
A_\tau\theta(t):=
\begin{cases}
\displaystyle\frac1\tau\int_t^{t+\tau}\theta(s) {\,\mathrm{d}s},
&0\le t\le T-\tau,\\[6pt]
\displaystyle\frac1\tau\int_{T-\tau}^{T}\theta(s) {\,\mathrm{d}s},
&T-\tau<t\le T.
\end{cases}
\]
By the translation constraint and  {the} monotonicity of
$\omega$,
\[
\|A_\tau\theta-\theta\|_{L^1} \le \frac1\tau\int_0^\tau\int_0^{T-\tau} |\theta(t+r)-\theta(t)|\dd {\,\mathrm{d}r}+2\tau \,\le M\omega(\tau)+2\tau\to0 
\]
uniformly in $\theta\in\Theta_M^{0,1}$ as $\tau \to 0$.

For each fixed $\tau$, the functions $A_\tau\theta$ satisfy
$\|A_\tau\theta\|_{L^\infty}\le1$, since $|\theta|=1$,
and 
\[
|A_\tau\theta(t')-A_\tau\theta(t)|
\le\frac2\tau|t'-t|,
\qquad t,t'\in[0,T].
\]
Thus, by Arzel\`a--Ascoli,
$\{A_\tau\theta:\theta\in\Theta_M^{0,1}\}$
is relatively compact in $C([0,T];\mathbb R^N)$,
hence in $L^1(0,T {;\mathbb R^N})$.
Since the approximation is uniform in $\theta$
as $\tau\to0$, $\Theta_M^{0,1}$ is relatively
compact in $L^1$.

Finally, $\Theta_M^{0,1}$ is closed in $L^1$:
 strong $L^1$ limits remain in
$\Theta^{0,1}$ by (a), and the translation inequalities
pass to the limit since $|I_{\theta_n}(\tau)-I_\theta(\tau)| \le2\|\theta_n-\theta\|_{L^1}.$
Hence $\Theta_M^{0,1}$ is compact in $L^1$.
By the observation in (b), it is also weak-$*$
compact in $L^\infty$.
\end{proof}

\begin{remark}[Several finite sets] \label{rem:elements}
Consider $p\ge1$ finite sets
$D_\alpha=\{x_{\alpha1},\ldots,x_{\alpha N_\alpha}\}$,
$\alpha=1,\ldots,p$, which may differ in size and
values. Only their cardinalities $N_\alpha$ are
relevant here. The corresponding selection sets are
\[
\begin{aligned}
\Theta^\Delta
&:=\{\theta=(\theta_1,\ldots,\theta_p):
\theta_\alpha:(0,T)\to\Delta_{N_\alpha}
\text{ measurable}\},\\
\Theta^{0,1}
&:=\{\theta\in\Theta^\Delta:
\theta_\alpha(t)\in
\{\delta_1,\ldots,\delta_{N_\alpha}\}
\text{ for a.e.\ }t\}
\end{aligned}
\]
with the norm
$|\theta|:=\sum_{\alpha,i}|\theta_{\alpha  {i}}|$ {.}
Then $|\theta(t)|=p$ for a.e.\ $t$.

Here and throughout, the index $\alpha$ corresponds to
the finite data set $D_\alpha$, while $i$ indexes its data points. For a single data set, the index $\alpha$ is omitted.
The set $\Theta_M^{0,1}$
is defined by the same translation constraint as for one
data set, using the norm above.

Parts (a) and (c) of Lemma~\ref{lem:compactTheta}
remain valid. Indeed, the unconstrained selection sets
are finite Cartesian products, so the arguments in (a)
apply componentwise. Part (b) also holds whenever
$\max_{\alpha=1,\ldots,p}N_\alpha\geq2$, since a finite
Cartesian product of nonempty sets is relatively compact
(respectively, closed) if and only if each factor is
relatively compact (respectively, closed).
Under this assumption,  {Table~\ref{tab:selector-compactness}} remains
valid as well.
In (c), the moving-average operator $A_\tau$ is applied
componentwise, and the estimates become
\[
\|A_\tau\theta\|_{L^\infty}\le p,\qquad
|A_\tau\theta(t')-A_\tau\theta(t)|
\le\frac{2p}{\tau}|t'-t|,
\]
and
\[
\|A_\tau\theta-\theta\|_{L^1}
\le M\omega(\tau)+2p\tau.
\]
From Section~\ref{sec:formulation} onward, selections
are understood in this sense.
\end{remark}

Table~\ref{tab:selector-compactness} summarizes the closedness
and relative compactness properties of the selection sets
in the strong $L^1$ and weak-$*$ $L^\infty$ topologies,
established in Lemma~\ref{lem:compactTheta} and
Remark~\ref{rem:elements}.

\begin{table}[t]
\centering
\begin{tabular}{llcc}
\toprule
Topology & Set & Closed & Relatively compact\\
\midrule
\multirow{3}{*}{Strong $L^1$}
  & $\Theta^{0,1}$   & yes & no   \\
  & $\Theta^\Delta$  & yes & no   \\
  & $\Theta_M^{0,1}$
  &  {\textbf{yes}}
  &  {\textbf{yes}} \\
\midrule
\multirow{3}{*}{Weak-$*$ $L^\infty$}
  & $\Theta^{0,1}$   & no  & yes   \\
  & $\Theta^\Delta$  &  {\textbf{yes}} &  {\textbf{yes}}  \\
  & $\Theta_M^{0,1}$
  &  {\textbf{yes}}
  &  {\textbf{yes}} \\
\bottomrule
\end{tabular}
\caption{Closedness and relative compactness of the  {selection} sets in the
strong $L^1$ and weak-$*$ $L^\infty$ topologies. 
A set is compact if and only if both entries are yes { (bold)}. }
\label{tab:selector-compactness}
\end{table}

\section{Problem formulation and non-existence}\label{sec:formulation}

In this section, we state the data-driven problem, reduce it to the stresses and the selection
of data points, and show that it may fail to have solutions.

Let $T>0$ and $d,p,k\ge1$. A system with degrees of freedom $q(t)\in\R^d$ and $p$ elements,
with stresses $\sigma(t)\in\R^p$ and strains $\varepsilon=Bq\in\R^p$, $B\in\R^{p\times d}$, obeys
\begin{equation}\label{eq:state}
  \Lop q+B^{ {\top}}\sigma=f\quad\text{in }\mathcal D'(0,T;\R^d),\qquad q^{(j)}(0^+)=q_j,\ j=0,\dots,k-1,
  \qquad \Lop q:=\sum_{j=0}^kA_j\,q^{(j)},
\end{equation}
with $A_j\in\R^{d\times d}$, $A_k$ invertible, and $q_j\in\R^d$. The load $f$ and the initial data
enter only through the \emph{stress-free response} $q_f$, the solution of \eqref{eq:state} with
$\sigma=0$, given by Duhamel's formula below with $f$ in place of $-B^{ {\top}}\sigma$ plus the free vibration
from the initial data. We take $f$ such that $q_f$ is defined and assume only
\begin{equation}\label{eq:qf}
  q_f\in L^2(0,T;\R^d).
\end{equation}
No assumption is made on $B$. Examples are a mass--spring network or
truss, $\Lop q=\mathbf M\ddot q+\mathbf C\dot q+\mathbf K_{\rm s}q$ ($k=2$, $\mathbf M$ invertible),
first-order dynamics, $\Lop q=\mathbf C\dot q+\mathbf K_{\rm s}q$ ($k=1$, $\mathbf C$ invertible), and a
single oscillator, $d=p=1$, $B=1$. 

Element $\alpha$ has a finite data set
$D_\alpha=\{(e_{\alpha i},s_{\alpha i})\}_{i=1}^{N_\alpha}\subset\R^2$, which
represents its constitutive behavior~\cite{KirchdoerferOrtiz2016}. 
For $k=2$, $\Lop q=\mathbf M\ddot q$, $B$ the identity and a
single global data set, the problem below is  {closely related to} the optimal-control formulation of
data-driven molecular dynamics in~\cite{Bulin2023}. Time-discrete data-driven formulations
of nonlinear dynamics, solved step by step, are developed in~\cite{RocciaLindGebhardt2026}, and
for electrical circuits in~\cite{GebhardtRocciaBossio2025};
the present global-in-time problem is their continuous-time counterpart.

The configuration is not an independent unknown: given $f$ and the initial data, it is determined
by the stress. Let $\mathcal E$ be the impulse response (fundamental solution) of $\Lop$, i.e., the
$d\times d$ matrix function with $\Lop\mathcal E=0$,
$\mathcal E^{(j)}(0)=0$ for $j<k-1$ and $\mathcal E^{(k-1)}(0)=A_k^{-1}$. Let
$S_0\sigma(t):=-\int_0^t\mathcal E(t-r)B^{ {\top}}\sigma(r) {\,\mathrm{d}r}$ be the solution of $\Lop q+B^{ {\top}}\sigma=0$ with zero initial
data (Duhamel). By linearity, the solution of \eqref{eq:state} for the stress $\sigma$ is given by the \emph{configuration map}
\begin{equation}\label{eq:configmap}
  S:L^2(0,T;\R^p)\to L^2(0,T;\R^d),\qquad S(\sigma):=q_f+S_0\sigma,
\end{equation}
which is affine, with constant part $q_f$ and linear part $S_0$.

\begin{lemma}[Configuration and strain maps]\label{lem:state}
$S_0$ is linear and bounded from $L^2(0,T;\R^p)$ into $H^k(0,T;\R^d)$, and compact from $L^2(0,T;\R^p)$ into $L^2(0,T;\R^d)$: if $\sigma_n\wto\sigma$ in $L^2$, then $S(\sigma_n)\to S(\sigma)$ in $L^2$. Hence the strain map
$ {\mathsf E}(\sigma):=BS(\sigma)=\varepsilon_f+\mathsf G\sigma$ is affine from $L^2(0,T;\R^p)$ into $L^2(0,T;\R^p)$,
with constant part $\varepsilon_f:=Bq_f$ and linear part $\mathsf G$; $\mathsf G$ and its adjoint are, for $\sigma,w\in L^2(0,T;\R^p)$,
\begin{equation}\label{eq:Gstar}
  \mathsf G\sigma(t)=-B\int_0^t\mathcal E(t-r)B^{ {\top}}\sigma(r) {\,\mathrm{d}r},\qquad
  \mathsf G^*w(t)=-B\int_t^T\mathcal E(r-t)^{ {\top}}B^Tw(r) {\,\mathrm{d}r} ,
\end{equation}
and $\mathsf G$ is compact on $L^2(0,T;\R^p)$: if $\sigma_n\wto\sigma$ in $L^2$, then $ {\mathsf E}(\sigma_n)\to {\mathsf E}(\sigma)$ in $L^2$.
\end{lemma}

\begin{proof}
Since $\mathcal E$ is smooth and $\mathcal E^{(j)}(0)=0$ for $j<k-1$, the derivatives of $S_0\sigma$ of order $j<k$ are
$-\int_0^t\mathcal E^{(j)}(t-r)B^{ {\top}}\sigma(r) {\,\mathrm{d}r}$, bounded by $C\|\sigma\|_{L^2}$ and vanishing at $t=0$. In particular,
$(S_0\sigma)^{(k-1)}$ is absolutely continuous (so that the fundamental theorem of calculus for Lebesgue integrals applies), and by $\mathcal E^{(k-1)}(0)=A_k^{-1}$ and $\Lop\mathcal E=0$,
$(S_0\sigma)^{(k)}=-A_k^{-1}(B^{ {\top}}\sigma+\sum_{j<k}A_j(S_0\sigma)^{(j)})\in L^2$. Hence $S_0\sigma\in H^k$ solves
$\Lop q+B^{ {\top}}\sigma=0$ with zero initial data. The formula for $\mathsf G^*$ follows by
exchanging the order of integration (Fubini). The compactness of $S_0$, and hence of $\mathsf G=BS_0$, follows from the boundedness into $H^k$ and the compact embedding $H^k\hookrightarrow L^2$, $k\ge1$~\cite{AdamsFournier2003}.
A compact operator maps weakly convergent sequences to strongly convergent ones. Since $q_f$ does not depend on $\sigma$, $S(\sigma_n)-S(\sigma)=S_0(\sigma_n-\sigma)$ and $ {\mathsf E}(\sigma_n)- {\mathsf E}(\sigma)=\mathsf G(\sigma_n-\sigma)$, so $\sigma_n\wto\sigma$ gives $S(\sigma_n)\to S(\sigma)$ and $ {\mathsf E}(\sigma_n)\to {\mathsf E}(\sigma)$ in $L^2$, and the
convergence requires nothing of $f$ beyond \eqref{eq:qf}, which also gives $S(\sigma),\varepsilon_f\in L^2$.
\end{proof}

Assumption \eqref{eq:qf} holds for $f\in L^2(0,T;\R^d)$, since then $q_f\in H^k(0,T;\R^d)$ by the argument of the proof with $f$ in place of $-B^{ {\top}}\sigma$, and, more generally, for every finite $\R^d$-valued Radon measure $f$,
including impulsive loads: $q_f(t)=q_h(t)+\int_{(0,t]}\mathcal E(t-r)\,df(r)$, with $q_h$ the free
vibration from the initial data, is bounded. We therefore work with the stress
$\sigma\in L^2(0,T;\R^p)$ as the only continuous unknown; $q=S(\sigma)$ and $ {\mathsf E}(\sigma)$ are derived
quantities, and all arguments below use only that $ {\mathsf E}(\cdot)$ is affine with compact linear part.

For $\kappa>0,$ a data point $x=(e,s),$ and a nonempty compact set $D\subset\R^2$ {,}
 {we} define  {the} half squared weighted distance to $D$ by
\begin{equation} \label{eq:Phi_D}
\Phi_D(\varepsilon,\sigma):=\min_{x\in D}c_x(\varepsilon,\sigma),   
\quad c_x(\varepsilon,\sigma):=\frac12\bigl(\kappa(\varepsilon-e)^2+\kappa^{-1}(\sigma-s)^2\bigr),   
\end{equation}
where the weight $\kappa$ makes strains and stresses commensurable. Element $\alpha$ uses
the weight $\kappa_\alpha$. The data-driven problem is
\begin{equation}\label{eq:Jmin}
  \inf_{\sigma\in L^2}\Jmin(\sigma),\qquad
  \Jmin(\sigma):=\sum_{\alpha=1}^p\int_0^T\Phi_{D_\alpha}\bigl( {\mathsf E_\alpha}(\sigma),\sigma_\alpha\bigr)\dd .
\end{equation}
A \emph{ {selection}}  {assigns to each element and each time a data point (binary selection) or a mixture of data points; binary selections and mixtures form the sets} $\Theta^{0,1}\subset\Theta^\Delta$ of Section~\ref{sec:prelim}.
For $\theta\in\Theta^\Delta$ the selected data are
$e_{\alpha,\theta}:=\sum_i\theta_{\alpha i}e_{\alpha i}$ and $s_{\alpha,\theta}:=\sum_i\theta_{\alpha i}s_{\alpha i}$, so that
$\theta_\alpha(t)=\delta_i$ selects the point $x_{\alpha,\theta}(t):=(e_{\alpha,\theta}(t),s_{\alpha,\theta}(t))=(e_{\alpha i},s_{\alpha i})$ at time $t$. We write
$e_\theta:=(e_{\alpha,\theta})_\alpha$, $s_\theta:=(s_{\alpha,\theta})_\alpha$, and
$\mathsf K:=\operatorname{diag}(\kappa_1,\dots,\kappa_p)$. 
The cost of a stress $\sigma$ and a selection $\theta$ is
half the squared distance between the trajectory $( {\mathsf E}(\sigma),\sigma)$ and the selected data
trajectory,
$$
  \J(\sigma,\theta):=\frac12\int_0^T\Bigl(\bigl( {\mathsf E}(\sigma)-e_\theta\bigr)\cdot\mathsf K\bigl( {\mathsf E}(\sigma)-e_\theta\bigr)
  +(\sigma-s_\theta)\cdot\mathsf K^{-1}(\sigma-s_\theta)\Bigr)\dd ,
$$
or equivalently,
\begin{equation}\label{eq:J}
\J(\sigma,\theta) =\frac12\left( \| {\mathsf E}(\sigma)-e_\theta\|_{ {\mathsf K}}^2 +\|\sigma-s_\theta\|_{ {\mathsf K^{-1}}}^2 \right),
\end{equation}
where $\|\cdot\|_{ {\mathsf K}}$ and $\|\cdot\|_{ {\mathsf K^{-1}}}$ are norms  equivalent to the standard norm on $L^2(0,T;\R^p)$, given by
$$
\|u\|_{ {\mathsf K}}^2:=\int_0^T u\cdot\mathsf Ku\dd
\quad\text{and}\quad
\|u\|_{ {\mathsf K^{-1}}}^2:=\int_0^T u\cdot\mathsf K^{-1}u\dd.
$$
Choosing the nearest data point at every time $t \in (0,T)$ (the smallest
index $i_\alpha(t)$ in case of ties) yields a measurable binary selection $\theta_\alpha(t)=\delta_{i_\alpha(t)}$ that attains the pointwise minimum. Hence, for every
$\sigma\in L^2,$
\begin{equation}\label{eq:Jmin_equivalence}
\Jmin(\sigma)=\min_{\theta\in\Theta^{0,1}}\J(\sigma,\theta).
\end{equation}
Thus, the original problem is equivalent to minimizing
$\J$ over $L^2\times\Theta^{0,1}.$  {As in Remark~\ref{rem:elements}, the index $\alpha$ is omitted in the scalar case.}

\begin{lemma}[Coercivity, continuity and lower semicontinuity]\label{lem:lsc}
\begin{enumerate}
    \item[(a)] For every $\theta\in\Theta^\Delta$,
    \[
        \J(\sigma,\theta)\geq
        \frac{1}{4\kappa_{\max}}\|\sigma\|_{L^2}^2-C_D, \quad \mbox{ where }
        \kappa_{\max}:=\max_\alpha\kappa_\alpha  \mbox{ and } C_D:=\frac{T}{2}\sum_\alpha\kappa_\alpha^{-1} \max_i s_{\alpha i}^2.
    \]
     \item[(b)] There exists a constant $C>0$, depending only 
    on the data, such that for all 
    $\theta,\vartheta\in\Theta^\Delta$,
    \[
        \|e_\theta-e_\vartheta\|_{L^2}^2
        +\|s_\theta-s_\vartheta\|_{L^2}^2
        \leq C\|\theta-\vartheta\|_{L^1}.
    \]

    \item[(c)] The functional $\J$ is jointly continuous on 
    $L^2\times\Theta^\Delta$ with respect to the strong 
    $L^2\times L^1$ topology.

    \item[(d)] If $\sigma_n {\wto}\sigma$ in $L^2$   and $\Theta^\Delta\ni\theta_n\to\theta$ in $L^1$,  then $\theta\in\Theta^\Delta$ and $ \J(\sigma,\theta)\leq \liminf_{n\to\infty}\J(\sigma_n,\theta_n).$
\end{enumerate}
\end{lemma}

\begin{proof}
\textbf{(a)} Drop the strain term and use $(a-b)^2\ge\frac12a^2-b^2$ and $|s_{\alpha,\theta}|\le\max_i|s_{\alpha i}|$, since $s_{\alpha,\theta}$ is a convex combination of the $s_{\alpha i}$.

\noindent
\textbf{(b)} Let $e_{\max}:=\max_{\alpha,i}|e_{\alpha i}|$ and $s_{\max}:=\max_{\alpha,i}|s_{\alpha i}|$. Since $\theta_\alpha$ and $\vartheta_\alpha$ take values in the simplex, $\sum_i|\theta_{\alpha i}-\vartheta_{\alpha i}|\le2$ a.e. Hence,
\[
  |e_{\alpha,\theta}-e_{\alpha,\vartheta}|^2
  =\Bigl|\sum_i e_{\alpha i}(\theta_{\alpha i}-\vartheta_{\alpha i})\Bigr|^2
  \le e_{\max}^2\Bigl(\sum_i|\theta_{\alpha i}-\vartheta_{\alpha i}|\Bigr)^2
  \le 2e_{\max}^2\sum_i|\theta_{\alpha i}-\vartheta_{\alpha i}|,
\]
and the same estimate holds for the stresses with $s_{\max}$. Summing over $\alpha$ and integrating yields
\[
  \|e_\theta-e_\vartheta\|_{L^2}^2+\|s_\theta-s_\vartheta\|_{L^2}^2
  \le 2(e_{\max}^2+s_{\max}^2)\|\theta-\vartheta\|_{L^1}.
\]

\noindent
\textbf{(c)} Let $\sigma_n\to\sigma$ in $L^2$ and $\theta_n\to\theta$ in $L^1$ with $\theta_n,\theta\in\Theta^\Delta$. By Lemma~\ref{lem:state} and (b), $ {\mathsf E}(\sigma_n)\to {\mathsf E}(\sigma)$, $e_{\theta_n}\to e_\theta$ and $s_{\theta_n}\to s_\theta$ in $L^2$. Thus both terms in \eqref{eq:J}
are continuous in the strong $L^2\times L^1$ topology.

\noindent
\textbf{(d)} Let $\sigma_n\wto\sigma$ in $L^2$ and 
$\Theta^\Delta\ni\theta_n\to\theta$ in $L^1.$ 
By Lemma~\ref{lem:compactTheta}(a), $\theta\in\Theta^\Delta.$
By Lemma~\ref{lem:state}, $ {\mathsf E}(\sigma_n)\to
 {\mathsf E}(\sigma)$ strongly in $L^2$, and by (b), 
$e_{\theta_n}\to e_\theta$ strongly in $L^2.$ 
Hence, by the Minkowski inequality and equivalence of the norms,
$$
\| {\mathsf E}(\sigma_n)-e_{\theta_n}\|_{ {\mathsf K}}^2
\to \| {\mathsf E}(\sigma)-e_\theta\|_{ {\mathsf K}}^2.
$$
Moreover, since $\sigma_n\wto\sigma$ in $L^2$ and, by (b), 
$s_{\theta_n}\to s_\theta$ strongly in $L^2$, we have $\sigma_n-s_{\theta_n}\wto\sigma-s_\theta$ in $L^2,$ and thus
$\mathsf K^{-1/2}(\sigma_n-s_{\theta_n}) \wto\mathsf K^{-1/2}(\sigma-s_\theta)$ in $L^2.$
By weak lower semicontinuity of the squared $L^2$ norm, we obtain the stated inequality.
\end{proof}

Lemma~\ref{lem:lsc} provides coercivity in the stress and lower semicontinuity of $\J$ for weak convergence in $L^2$ of the stresses and strong convergence in $L^1$ of the selections. Coercivity gives weakly convergent subsequences of stresses, but the binary selection set is not compact in strong $L^1$. In general, only weak-$*$ convergence of selections is available, and the limits may be mixtures of data points. Consequently, the direct method does not guarantee existence. The following proposition shows that a minimizer may indeed fail to exist.

\begin{proposition}[Non-existence]\label{prop:nonexist}
Let $d=p=1$, $B=1$, $\Lop$ of any order $k\ge1$, $f=0$, zero initial data, and
$D=\{(0,-1),(0,1)\}$. Then $\inf_{\sigma\in L^2}\Jmin(\sigma)=0$, and the infimum is not attained.
\end{proposition}

\begin{proof}
For the given data,
$$
\Jmin(\sigma)=\frac12\int_0^T
\left(
\kappa S(\sigma)^2+
\kappa^{-1}\min\{(\sigma-1)^2,(\sigma+1)^2\}
\right)\dd.
$$
Let $\sigma_n(t):=\operatorname{sign}(\sin(2\pi nt/T))$. Then $\sigma_n\wsto0$ in $L^\infty(0,T)$~\cite{CioranescuDonato1999}, hence $\sigma_n\wto0$ in $L^2 (0,T),$ so $ {\mathsf E}(\sigma_n)=S(\sigma_n)\to S(0)=0$ in $L^2(0,T)$ by Lemma~\ref{lem:state}. 
Since $\sigma_n(t)\in\{\pm1\}$ a.e., $\Jmin(\sigma_n)={\kappa}\|S(\sigma_n)\|_{L^2}^2/2 \to 0,$ so $\inf_{\sigma\in L^2}\Jmin(\sigma)=0$, since $\Jmin\ge0.$
The infimum cannot be attained {, since} $\Jmin(\sigma)=0$ requires both $S(\sigma)=0$ and $\sigma(t)\in\{\pm1\}$ a.e., whereas
$S(\sigma)=0$ implies $\sigma=f= 0$ by \eqref{eq:state}, a contradiction.
\end{proof}

\begin{figure}[t]
  \centering
  \includegraphics[width=\textwidth]{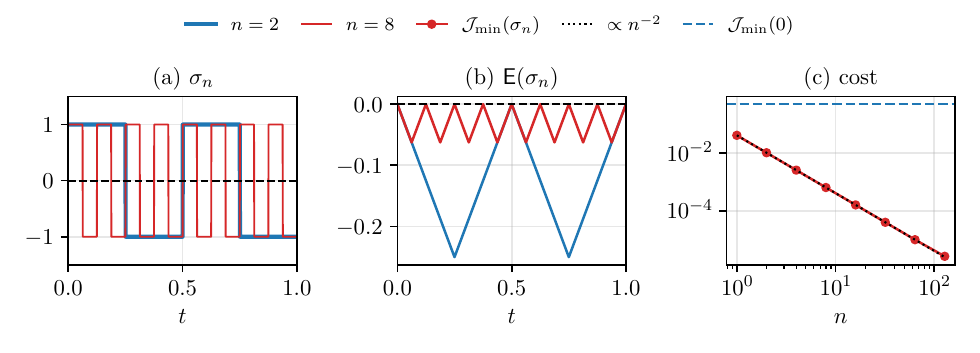}
  \caption{Non-existence (Proposition~\ref{prop:nonexist}): stresses, strains and costs of the sequence $\sigma_n$.}
  \label{fig:nonexistence}
\end{figure}

Figure~\ref{fig:nonexistence} illustrates the proposition for
$\Lop q=\dot q$ ($d=p=1, B=1,$ and $k=1$) and $T=\kappa=1.$
Then $S(\sigma)(t)=-\int_0^t\sigma( {r})\,\mathrm{d} {r}$ and the stresses $\sigma_n$ of the proof, shown in panel~(a), produce triangle-wave
strains $\varepsilon_n= {\mathsf E(\sigma_n)=}S(\sigma_n)$ of amplitude $T/(2n),$ shown in panel~(b). 
Direct integration gives
\[
\Jmin(\sigma_n)
=\frac{\kappa}{2}\int_0^T\varepsilon_n^2\,\mathrm{d}t = \frac\kappa2\,2n\int_0^{\frac{T}{2n}}r^2\,\mathrm{d}r
=\frac{\kappa T^3}{24n^2}\to0.
\]
In contrast, $\Jmin(0)=T/(2\kappa)>0$, demonstrating the
failure of lower semicontinuity along $\sigma_n\wto0$ in $L^2(0,T)$ as shown in panel~(c).

The scalar example can be embedded as a decoupled component of a larger system, which yields
examples of non-attainment in systems with several degrees of freedom. The obstruction is the
nonconvexity of $\Phi_D$ in the stress {,} which allows oscillating stresses to approach an infimum that is not attained.
By contrast, finite-dimensional problems with finitely many data points, such as finite element discretizations of static data-driven elasticity, always admit minimizers~\cite{GebhardtLangeSteinbach2025}. Here, non-attainment arises from the continuum of possible switching times.

\section{Restoring existence}\label{sec:existence}

In this section {,} we consider two approaches to restore existence.
The first relaxes the problem by convexifying the
distance to the data in the stress variable, preserving
the infimum of the original problem. The second retains the original functional and binary
data selections, but restricts their switching in time
to ensure existence of a minimizer.

\subsection{Relaxation preserving the original infimum} \label{sec:relaxed}

Proposition~\ref{prop:nonexist} shows that oscillations in
$\sigma_n$ may lead to non-attainment due to the nonconvexity
of $\Phi_D(\varepsilon,\cdot)$. One way to restore existence
is to admit mixtures of data points by extending the
selection space from $\Theta^{0,1}$ to $\Theta^\Delta$.
However, minimizing $\J$ over $\Theta^\Delta$ amounts to
replacing each data set $D_\alpha$ by its convex hull in
the  {strain--stress} plane. This changes the original problem
and may strictly decrease its infimum.

By Lemma~\ref{lem:state}, weak convergence of stresses
implies strong convergence of the corresponding strains. 
This motivates convexifying the distance to the data only
with respect to the stress, independently for each material
element. Omitting the element index $\alpha$, we denote by
$\varphi_D(\varepsilon,\cdot)$ the convex envelope of
$\Phi_D(\varepsilon,\cdot)$ for fixed $\varepsilon\in\R.$
As shown below, this relaxation preserves the infimum
of the original problem.

\begin{figure}[tbp]
  \centering
  \includegraphics[width=\textwidth]{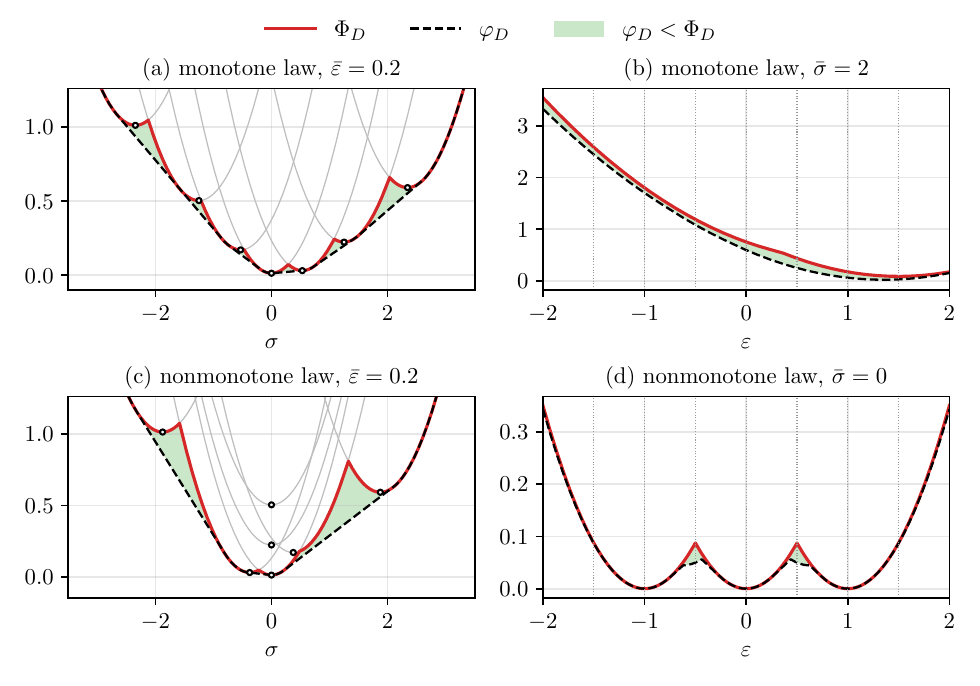}
  \caption{The distance $\Phi_D$ (solid) and its convexification $\varphi_D$ in the stress (dashed), with $\kappa=0.7$, for the monotone
    law $s=e+e^3/4$ (top) and the nonmonotone law $s=-e+e^3$ (bottom); left: fixed $\bar\varepsilon$, right: fixed $\bar\sigma$.}
  \label{fig:envelope}
\end{figure}

\begin{lemma}[Convex envelope of finite data]\label{lem:envelope}
Let $D=\{x_i\}_{i=1}^N$ be a nonempty finite data set. For every fixed $\varepsilon\in\R$, the convex envelope  of $\Phi_D(\varepsilon,\cdot)$  is given by
\[
  \varphi_D(\varepsilon,\sigma)   =\min_{\vartheta\in\Delta_N}\frac12\Bigl(  \kappa\sum_i\vartheta_i(\varepsilon-e_i)^2   +\kappa^{-1}(\sigma-s_\vartheta)^2\Bigr),
  \qquad s_\vartheta:=\sum_i\vartheta_is_i,
\]
for every $\sigma\in\R.$  Moreover, the minimum is attained 
at some $\vartheta$ with at most two nonzero entries.
The function $\varphi_D$ is in general not convex in 
$\varepsilon.$
\end{lemma}

\begin{proof}
Fix $\varepsilon$ and let $g(\sigma)$ denote the minimum, which is attained since $\Delta_N$ is compact and the bracket is continuous. The bracket is jointly convex in $(\sigma,\vartheta)$, so $g$ is
convex in $\sigma$, and $\vartheta=\delta_i$ gives $g\le c_{x_i}(\varepsilon,\cdot)$, hence $g\le\Phi_D(\varepsilon,\cdot)$, and
$g\le\varphi_D(\varepsilon,\cdot)$, since $g$ is convex and $\varphi_D(\varepsilon,\cdot)$ is the largest convex minorant of $\Phi_D(\varepsilon,\cdot)$. Conversely, with $r_i:=s_i+\sigma-s_\vartheta$,  {one half of} the
bracket equals $\sum_i\vartheta_ic_{x_i}(\varepsilon,r_i)\ge\sum_i\vartheta_i\varphi_D(\varepsilon,r_i)\ge\varphi_D(\varepsilon,\sigma)$, the last inequality by convexity (Jensen's inequality), since $\sum_i\vartheta_ir_i=\sigma$. Next, let
$\vartheta$ be a minimizer with at least three nonzero entries, among them  {$i,j,l$. The vector $v$ with $v_i=s_j-s_l$, $v_j=s_l-s_i$,
$v_l=s_i-s_j$, or with $v_i=1$, $v_j=-1$ if $s_i=s_j=s_l$, and all other entries zero, is nonzero and satisfies
$\sum_mv_m=0$ and $\sum_mv_ms_m=0$. Hence $\vartheta+\gamma v$} has the same stress $s_\vartheta$, and the bracket changes linearly in $\gamma$.
Moving in the direction in which it does not increase, until an entry vanishes, keeps  {$\vartheta+\gamma v$} in $\Delta_N$ and
yields a minimizer with fewer nonzero entries. A minimizer with the fewest nonzero entries therefore has at most two.
Finally, $\varphi_D$ need not be convex in $\varepsilon$: in Figure~\ref{fig:envelope}(d), three data points have the stress $s=0$, at $e=-1,0,1$, so
$\varphi_D(\cdot,0)$ vanishes at these strains and is positive between them.
\end{proof}

Geometrically, $\varphi_D(\varepsilon,\cdot)$ consists of pieces of the parabolas $c_{x_i}(\varepsilon,\cdot)$, where
$\varphi_D=\Phi_D$ and a single data point is selected, and of straight segments, where $\varphi_D<\Phi_D$: on a segment with
two data points, $\sigma-s_\vartheta$ is constant, so $\varphi_D$ is affine in $\sigma$ with slope $(\sigma-s_\vartheta)/\kappa$, the common tangent of $c_{x_i}$ and $c_{x_j}$
at $r_i$ and $r_j$. 
Each affine segment connects two parabolas associated
with two data points, which explains why mixtures of
at most two data points suffice.


Since $0\leq\varphi_D(\varepsilon,\cdot)\leq\Phi_D(\varepsilon,\cdot)<\infty$, the convex envelope
$\varphi_D(\varepsilon,\cdot)$ is finite on $\R$ and hence continuous. Thus, by the Fenchel--Moreau
theorem~\cite{EkelandTemam1976}, $\varphi_D(\varepsilon,\cdot)=\Phi_D(\varepsilon,\cdot)^{**},$ where $u^{**}$ denotes the biconjugate of $u$.

Figure~\ref{fig:envelope} illustrates Lemma~\ref{lem:envelope} for data sampled from a graph: seven points on $[-1.5,1.5]$ of
the monotone law $s=e+e^3/4$ (top) and of the nonmonotone double-well law $s=-e+e^3$ (bottom), with $\kappa=0.7$. The  {gray} lines in
(a) and (c) are the parabolas $c_{x_i}(\bar\varepsilon,\cdot)$ of the data points, with vertices $(s_i,\kappa(\bar\varepsilon-e_i)^2/2)$
(circles), and the shading marks $\varphi_D<\Phi_D$. For fixed strain,
$\varphi_D$ bridges the kinks of $\Phi_D$ by mixtures of two data points, sub-figures (a) and (c). For fixed
stress, the strain dependence is not convexified: $\varphi_D$ follows $\Phi_D$ closely, sub-figure (b), and, for a
nonmonotone law, which attains the same stress at several strains, $\varphi_D$ has several wells and is not
convex in $\varepsilon$, sub-figure (d).  {The nonconvexity in $\varepsilon$ is not restricted to nonmonotone laws: for fixed $\sigma$, $\varphi_D(\cdot,\sigma)$ is at most $(\sigma-s_i)^2/(2\kappa)$ at each data strain $e_i$ and, by Lemma~\ref{lem:envelope}, at least $(\kappa/2)\min_i(\varepsilon-e_i)^2$ in between; it therefore has several wells whenever several data points have nearly the same stress, as for monotone laws with saturation such as $s=\tanh(e)$.}

The lemma identifies the cost of mixtures. For $\theta\in\Theta^\Delta$ let
\begin{equation}\label{eq:JDelta}
  \J^\Delta(\sigma,\theta):=\frac12\sum_{\alpha=1}^p\int_0^T\Bigl(\kappa_\alpha\sum_i\theta_{\alpha i}\bigl( {\mathsf E_\alpha}(\sigma)-e_{\alpha i}\bigr)^2
  +\kappa_\alpha^{-1}\bigl(\sigma_\alpha-s_{\alpha,\theta}\bigr)^2\Bigr)\dd .
\end{equation}
For binary $\theta$  {and every $\varepsilon_\alpha\in\R$}, $\sum_i\theta_{\alpha i}(\varepsilon_\alpha-e_{\alpha i})^2=(\varepsilon_\alpha-e_{\alpha,\theta})^2$, so $\J^\Delta=\J$ on $L^2\times\Theta^{0,1}.$
For fixed $\sigma\in L^2$, the minimization over $\Theta^\Delta$
can be performed pointwise in time and independently for each
element. Indeed, by Lemma~\ref{lem:envelope}, a pointwise
minimizer can be chosen to involve at most two data points, 
the optimal weight of each pair is an explicit formula in $(\varepsilon_\alpha,\sigma_\alpha)$, and selecting the first optimal pair among finitely many pairs yields a measurable minimizing selection. Hence,
\begin{equation}\label{eq:relaxed_reduced}
\min_{\theta\in\Theta^\Delta} {\J^\Delta}(\sigma,\theta)
=\sum_{\alpha=1}^p\int_0^T
\varphi_{D_\alpha}( {\mathsf E_\alpha}(\sigma),\sigma_\alpha)
 {\dd}.
\end{equation}

\begin{lemma}[Properties of the relaxed functional]
\label{lem:relaxedproperties}
\begin{enumerate}
    \item[(a)] The coercivity estimate of 
    Lemma~\ref{lem:lsc}(a) holds for $\J^\Delta$.

    \item[(b)] The functional $\J^\Delta$ is jointly continuous 
    on $L^2\times\Theta^\Delta$ with respect to the strong 
    $L^2\times L^1$ topology.

    \item[(c)] If $\sigma_n {\wto}\sigma$ in $L^2$ and 
    $\Theta^\Delta\ni\theta_n {\wsto}\theta$ in $L^\infty$, 
    then $\theta\in\Theta^\Delta$ and
    $  \J^\Delta(\sigma,\theta) \leq\liminf_{n\to\infty}\J^\Delta(\sigma_n,\theta_n).$
    \item[(d)] For every $(\sigma,\theta)\in L^2\times\Theta^\Delta$, 
    there exist sequences $\sigma_n {\wto}\sigma$ in $L^2$ 
    and $\Theta^{0,1}\ni\theta_n {\wsto}\theta$ in $L^\infty$ 
    such that $ \J(\sigma_n,\theta_n)\to\J^\Delta(\sigma,\theta).$
\end{enumerate}
\end{lemma}

\begin{proof}
\textbf{(a)}
 Since the stress terms of $\J$ and $\J^\Delta$ coincide 
and the strain terms are nonnegative, the argument of 
Lemma~\ref{lem:lsc}(a) applies.

\noindent
\textbf{(b), (c)} First, we show that the strain term is sequentially 
continuous with respect to weak convergence in $L^2$ of the 
stresses and weak-$*$ convergence in $L^\infty$ of the selections.
Let $\sigma_n {\wto}\sigma$ in $L^2$ and 
$\Theta^\Delta\ni\theta_n {\wsto}\theta$ in $L^\infty$. 
By Lemma~\ref{lem:compactTheta}(a), $\theta\in\Theta^\Delta$. 
Moreover, by Lemma~\ref{lem:state}, 
$ {\mathsf E}(\sigma_n)\to {\mathsf E}(\sigma)$ in $L^2$. Hence, 
for every $\alpha$ and $i$,
$$
     {\chi_n}:=( {\mathsf E_\alpha}(\sigma_n)-e_{\alpha i})^2
    \to  {\chi}:=( {\mathsf E_\alpha}(\sigma)-e_{\alpha i})^2
    \quad\text{in }L^1.
$$
Consequently, since $|\theta_{n,\alpha i}|\leq 1$ and 
$\theta_n {\wsto}\theta$ in $L^\infty,$
$$
    \int_0^T\theta_{n,\alpha i} {\chi_n}\dd
    -\int_0^T\theta_{\alpha i} {\chi}\dd \,= \,
    \int_0^T\theta_{n,\alpha i}( {\chi_n-\chi})\dd  +\int_0^T(\theta_{n,\alpha i}-\theta_{\alpha i}) {\chi}\dd  \to 0 {.}
$$

For the stress term, if $\sigma_n\to\sigma$ in $L^2$ and
$\theta_n\to\theta$ in $L^1$, then
$s_{\theta_n}\to s_\theta$ in $L^2$ by
Lemma~\ref{lem:lsc}(b). Thus, the stress term converges.
Since the selections are uniformly bounded in $L^\infty$,
their strong $L^1$ convergence implies weak-$*$ convergence
in $L^\infty$, so the strain term also converges, which proves (b).

If instead $\sigma_n {\wto}\sigma$ in $L^2$ and 
$\theta_n {\wsto}\theta$ in $L^\infty$, then
$s_{\theta_n} {\wto} s_\theta$ in $L^2$, and hence
$\sigma_n-s_{\theta_n} {\wto}\sigma-s_\theta$ in $L^2$.
By weak lower semicontinuity of the squared weighted norm
and convergence of the strain term, we obtain (c).

\noindent
\textbf{(d)} By Lemma~\ref{lem:compactTheta}(a), there exists a sequence 
$\theta_n\in\Theta^{0,1}$ such that 
$\theta_n {\wsto}\theta$ in $L^\infty$. Define
$\sigma_n:=\sigma-s_\theta+s_{\theta_n}.$
Then $\sigma_n {\wto}\sigma$ in $L^2$ and
$\sigma_n-s_{\theta_n}=\sigma-s_\theta$, so the stress terms 
coincide, while the strain terms converge as shown above.
Since $\J=\J^\Delta$ on binary selections, we obtain
$\J(\sigma_n,\theta_n)=\J^\Delta(\sigma_n,\theta_n)
\to\J^\Delta(\sigma,\theta)$.
\end{proof}

Parts (c) and (d) of Lemma~\ref{lem:relaxedproperties} show that
$\J^\Delta$ is the relaxation of $\J$ with respect to weak 
convergence in $L^2$ of the stresses and weak-$*$ convergence 
in $L^\infty$ of the selections. 

\begin{theorem}[Existence for the relaxed problem]\label{thm:relaxedexist}
$\J^\Delta$ attains its minimum on $L^2\times\Theta^\Delta$, and
$$\min_{L^2\times\Theta^\Delta}\J^\Delta=\inf_{L^2\times\Theta^{0,1}}\J=\inf_{L^2}\Jmin.$$
\end{theorem}

\begin{proof}
By Lemma~\ref{lem:relaxedproperties}(a), a minimizing sequence $(\sigma_n,\theta_n)$ for $\J^\Delta$ is bounded in its stress component. Thus, up to a subsequence, $\sigma_n\wto\sigma$ in $L^2.$ By Lemma~\ref{lem:compactTheta}(a), $\theta_n\wsto\theta\in\Theta^\Delta$ in $L^\infty$, and Lemma~\ref{lem:relaxedproperties}(c) implies that  {$(\sigma^*,\theta^*):=(\sigma,\theta)$} is a minimizer. Since $\J^\Delta=\J$ on $L^2\times\Theta^{0,1}$, $\min\J^\Delta\le\inf\J$. 
Applying Lemma~\ref{lem:relaxedproperties}(d) to the minimizer
$(\sigma^*,\theta^*)$, we obtain a sequence
$(\sigma_n,\theta_n)\in L^2\times\Theta^{0,1}$ such that
$$
\inf\J\leq\J(\sigma_n,\theta_n)
=\J^\Delta(\sigma_n,\theta_n)
\to\J^\Delta(\sigma^*,\theta^*)
=\min\J^\Delta,
$$
which gives the reverse inequality.
Finally, the last equality in the theorem follows from
\eqref{eq:Jmin_equivalence}.
\end{proof}

Theorem~\ref{thm:relaxedexist} shows that mixtures always lead to a solution, whose value is the infimum of the original problem. 

\subsection{Switching constraint preserving binary selections}\label{sec:switching_constraint}

The relaxed problem in Section~\ref{sec:relaxed}
restores existence and preserves the infimum of the original
problem, but admits mixtures of data points instead of
binary assignments. If binary selections
$\theta\in\Theta^{0,1}$ are to be preserved, existence
can instead be restored by restricting their switching
in time, at the possible cost of increasing the infimum. 

In this section, we use the set $\Theta^{0,1}_M$ of binary selections with bounded translations \eqref{eq:I(h)} of Section~\ref{sec:prelim}, with the modulus $\omega$ of \eqref{eq:omega}, and consider
\begin{equation}\label{eq:PM}
  \min_{(\sigma,\theta)\in L^2\times\Theta^{0,1}_M}\J(\sigma,\theta).
\end{equation}
Bounds of this kind are a well-established remedy for the non-existence caused by oscillating
or switching variables: perimeter penalization in optimal design~\cite{AmbrosioButtazzo1993},
slope constraints in topology optimization~\cite{PeterssonSigmund1998}, and total variation
regularization in integer optimal control~\cite{LeyfferManns2022} restore existence by
ensuring compactness of the admissible set, see Table \ref{tab:selector-compactness}. 

\begin{remark}[Role of the constraint]\label{rem:role}
The constraint $\theta\in\Theta^{0,1}_M$ is the tool that prevents oscillations of the selection at small scales. It
leaves switching at coarse scales possible, but it forces
$I_\theta(\tau)\le M\omega(\tau)\to0$ as $\tau\to0$, uniformly over the admissible set, so that a
sequence of admissible selections cannot concentrate its switching at ever finer scales. 

For example, as in the proof of Proposition~\ref{prop:nonexist}
(Figure~\ref{fig:nonexistence}(a)), consider binary selections $\theta_n$ alternating between two data points with period $T/n$.
Although each $\theta_n$ is binary, $\theta_n {\wsto}(1/2,1/2)$ in $L^\infty$. For 
$\omega(\tau)=\tau$, these selections satisfy the translation bound at $\tau=T/(2n)$ only if $n\le(M+2)/4$; for larger $n$ they leave $\Theta^{0,1}_M$.
\end{remark}

\begin{figure}[tbp]
  \centering
  \includegraphics[width=\textwidth]{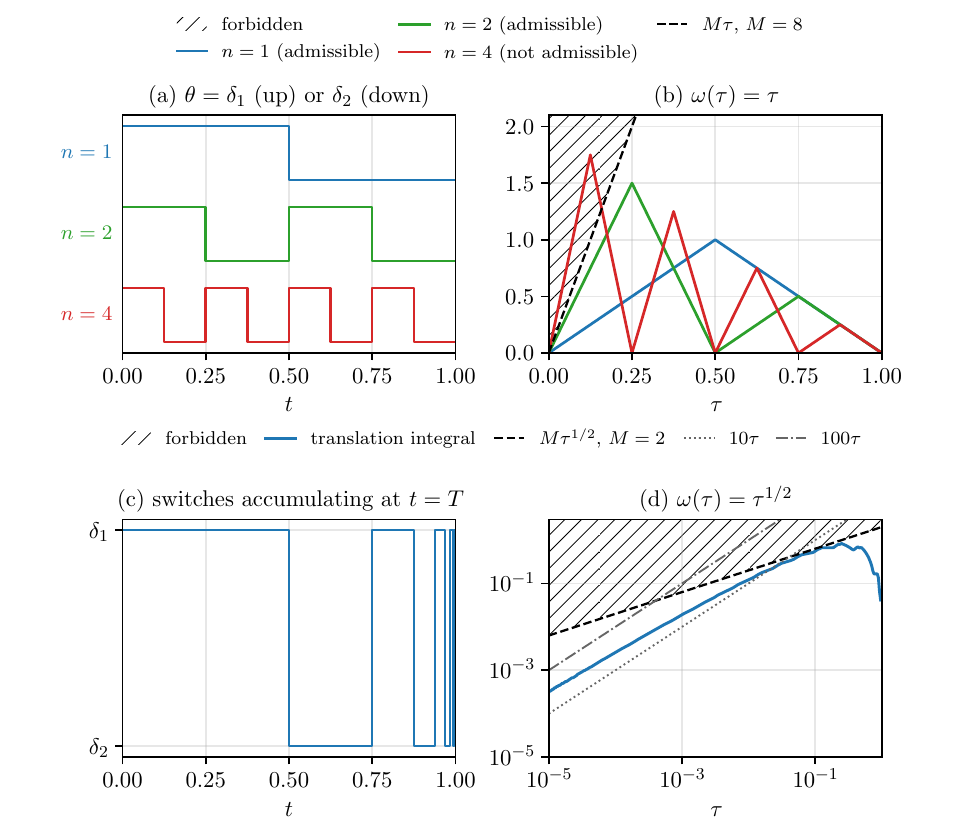}
  \caption{The switching constraint (Remarks~\ref{rem:role} and~\ref{rem:omega}): binary selections and their
    translation integrals for $\omega(\tau)=\tau$ (a, b) and $\omega(\tau)=\tau^{1/2}$ (c, d).}
  \label{fig:constraint}
\end{figure}

Figure~\ref{fig:constraint} (a,b) illustrates the selections and the translation bound for one element with two data points, $T=1$,
$\omega(\tau)=\tau$ and $M=8$. The selections in Figure~\ref{fig:constraint}(a) switch $2n-1$ times, with period $T/n$. Their translation
integrals $I_\theta(\tau)$ in Figure~\ref{fig:constraint}(b) grow with slope $2(2n-1)$, twice the number of switches, for small $\tau$ and reach
$2(T-\tau)$ at $\tau=T/(2n)$. For $n=1$ and $n=2$ they stay below $M\tau$, outside the forbidden region ( {hatched}), so these selections
belong to $\Theta^{0,1}_M$; for $n=4$ the curve enters it at small shifts, in agreement with $n\le(M+2)/4$.

\begin{remark}[Choice of $\omega$]\label{rem:omega}
The modulus $\omega$ determines which switching
patterns are admissible. For $\omega(\tau)=\tau$, $\theta\in\Theta^{0,1}_M$ means that $\theta$ has bounded variation with total variation at most
$M$~\cite{AFP2000}, i.e., at most $M/2$ switches. For $\omega(\tau)=\tau^\beta$, $0<\beta<1$, 
the set  $\Theta_M^{0,1}$ also admits binary selections with infinitely many switches and infinite total variation.

For any modulus $\omega(\tau)\to0$ as $\tau\to0$, the uniform translation bound ensures relative compactness in $L^1$, by Lemma~\ref{lem:compactTheta}.
Thus, compactness does not require bounded variation.
The condition $c_\omega>0$ is not needed for existence at fixed $M$. Since the translation constraint must hold for every $\tau\in(0,T)$, if $c_\omega=0$, only constant selections are admissible, regardless of $M$. By contrast, $c_\omega>0$ ensures that any binary
selection with  {$\nu$} switches belongs to $\Theta_M^{0,1}$ whenever $M\ge 2 {\nu}/c_\omega$. This property is used in the  {recovery sequence of Theorem~\ref{thm:Gamma:1} and in Section~\ref{sec:partition}}.
\end{remark}

Figure~\ref{fig:constraint} (c, d) illustrates Remark~\ref{rem:omega} for $\omega(\tau)=\tau^{1/2}$. The
selection in sub-figure (c) switches at $t=T-2^{- {j}}T$, $ {j}\ge1$, with switching intervals that halve, so it has
infinitely many switches and infinite total variation, and it violates the constraint for $\omega(\tau)=\tau$ for every $M$.
Its translation integral in sub-figure (d) behaves like $2\tau\log_2(T/\tau)$ for small $\tau$: it eventually exceeds every line
$C\tau$, but stays below $M\tau^{1/2}$ with $M=2$, so this selection belongs to $\Theta^{0,1}_M$ for $\omega(\tau)=\tau^{1/2}$.

By Lemma~\ref{lem:compactTheta}, the uniform
translation bound makes $\Theta_M^{0,1}$
compact in $L^1$, with limits remaining binary.
This compactness is the key ingredient in the
following existence result.

\begin{theorem}[Existence under the switching constraint]
\label{thm:existence}
For every $M>0$, $\J$ attains its minimum on
$L^2\times\Theta_M^{0,1}$, and
$$
\min_{L^2\times\Theta_M^{0,1}}\J
\geq\inf_{L^2\times\Theta^{0,1}}\J
=\inf_{L^2}\Jmin.
$$
\end{theorem}
\begin{proof}
Since $\J\geq 0$ and every time-independent binary
selection belongs to $\Theta_M^{0,1}$, the infimum
is finite.
Let $(\sigma_n,\theta_n)$ be a minimizing sequence.
Since $\J(\sigma_n,\theta_n)$ is bounded, the coercivity
estimate of Lemma~\ref{lem:lsc}(a) implies that
$(\sigma_n)$ is bounded in $L^2.$
By the compactness of $\Theta_M^{0,1}$ in $L^1$
(Lemma~\ref{lem:compactTheta}(c)), we have, up to a common
subsequence, $\sigma_n\wto\sigma$ in $L^2$ and
$\theta_n\to\theta\in\Theta_M^{0,1}$ in $L^1.$
By Lemma~\ref{lem:lsc}(d),
$$
\J(\sigma,\theta)
\leq\liminf_{n\to\infty}\J(\sigma_n,\theta_n)
=\inf_{L^2\times\Theta_M^{0,1}}\J,
$$
so $(\sigma,\theta)$ is a minimizer.
Finally, the inequality follows from the inclusion
$\Theta_M^{0,1}\subseteq\Theta^{0,1}$,
and the last equality follows from
\eqref{eq:Jmin_equivalence}.
\end{proof}

Table~\ref{tab:functionals} compares the three optimization
problems and their properties. The direct method requires
bounded minimizing sequences, compactness of the admissible
sets, and lower semicontinuity in compatible topologies.
Coercivity of $\J,$ see Lemma~\ref{lem:lsc}(a), provides boundedness
of the stresses, while the compactness properties of the
selection sets are given in Lemma~\ref{lem:compactTheta} and summarized in Table~\ref{tab:selector-compactness}.

For the original problem, the binary selection set is not
compact in either topology, and the infimum may not be
attained (Proposition~\ref{prop:nonexist}).
For the relaxed problem,  {weak-$*$} compactness of
$\Theta^\Delta$ and lower semicontinuity of $\J^\Delta$
give existence while preserving the original infimum
(Theorem~\ref{thm:relaxedexist}).
Under the switching constraint, strong $L^1$ compactness
of $\Theta_M^{0,1}$ and lower semicontinuity of $\J$
ensure existence, although the minimum may increase
(Theorem~\ref{thm:existence}).

\begin{table}[htbp]
\centering
\setlength{\tabcolsep}{4pt}
\begin{tabular}{lccccc}
\toprule
Problem & Formulation &  {\begin{tabular}[b]{@{}c@{}} {Selection}\\ compactness\end{tabular}}
  &  {\begin{tabular}[b]{@{}c@{}}Lower semi-\\continuity\end{tabular}} &  {\begin{tabular}[b]{@{}c@{}}Existence\\ guaranteed\end{tabular}} &  {\begin{tabular}[b]{@{}c@{}}Optimal\\ value\end{tabular}} \\
\midrule
Original
  & $\displaystyle\inf_{L^2\times\Theta^{0,1}}\J$
  & neither topology
  & strong $L^1$
  & no
  & $\inf\J$ \\
Relaxed
  & $\displaystyle\min_{L^2\times\Theta^\Delta}\J^\Delta$
  &  {weak-$*$} $L^\infty$
  & both topologies
  & yes
  & $=\inf\J$ \\
 {\begin{tabular}[c]{@{}l@{}}Switching\\ constraint\end{tabular}}
  & $\displaystyle\min_{L^2\times\Theta_M^{0,1}}\J$
  & both topologies
  & both topologies
  & yes
  & $\ge\inf\J$ \\
\bottomrule
\end{tabular}
\caption{Comparison of the three optimization problems.
Here $\inf\J$ denotes the infimum of the original problem.
The two  {selection} topologies are strong $L^1$ and  {weak-$*$} $L^\infty$,
with weak $L^2$ convergence of stresses.
Lower semicontinuity refers to the functionals extended
by $+\infty$ outside their respective admissible domains.}
\label{tab:functionals}
\end{table}

\section{\texorpdfstring{$\Gamma$}{Γ}-convergence} \label{sec:Gamma}

In this section {,} we investigate how the approaches introduced in Section~\ref{sec:existence} are related and under what conditions the data-driven solutions recover the classical dynamics. We also establish convergence results for a time discretization of the selections, as preparation for numerical solution methods to be investigated separately. We first introduce the common setting and auxiliary results.

For each element $\alpha$, let
$D_{\alpha,n}\subset[-R,R]^2$ be nonempty finite data sets
converging in the Hausdorff distance to a nonempty compact
set $D_\alpha\subset[-R,R]^2$, with
\begin{equation} \label{eq:dH}
    d_H(D_{\alpha,n},D_\alpha)\leq\eta_n\to0,
\end{equation}
where $d_H$ is induced by the weighted norm
$ |(a,b)|_{\kappa_\alpha} :=(\kappa_\alpha a^2+\kappa_\alpha^{-1}b^2)^{1/2}.$
Fixed finite data, $D_{\alpha,n}\equiv D_\alpha$,
are included as a special case.

Let $N_{\alpha,n}$ denote the number of data points in
$D_{\alpha,n}$. We use $\Theta_n^{0,1}$, $\Theta_n^\Delta$,
$\J_n$ and $\J_n^\Delta$ to denote the selection sets
and cost functionals associated with the data sets
$D_{\alpha,n}$.

The common limiting functional considered in this
section is
$$
   \mathcal F(\sigma):=
    \sum_{\alpha=1}^p\int_0^T
    \varphi_{D_\alpha}
    \big( {\mathsf E_\alpha}(\sigma),\sigma_\alpha\big)
    \dd,
    \qquad \sigma\in L^2(0,T;\R^p).
$$
For finite  {data} sets $D_\alpha$, the functional
$\mathcal F$ coincides with the reduced relaxed functional
introduced in \eqref{eq:relaxed_reduced}, i.e., $  \mathcal F(\sigma)    =\min_{\theta\in\Theta^\Delta}\J^\Delta(\sigma,\theta).$
Thus, $\mathcal F$ extends the reduced relaxed functional
to general nonempty compact  {data} sets.

\begin{lemma}[Estimates]\label{lem:estimates}
Let $D,D'\subset[-R,R]^2$ be nonempty and compact. Then, for all $\varepsilon,\varepsilon',\sigma,\sigma'\in\R$ and $ {\mu}\in(0,1)$:
\begin{enumerate}
\item[(a)] \emph{Dependence on the strain.}
  \[
    |\varphi_D(\varepsilon,\sigma)-\varphi_D(\varepsilon',\sigma)|\le\frac\kappa2|\varepsilon-\varepsilon'|\bigl(|\varepsilon|+|\varepsilon'|+2R\bigr);
  \]
\item[(b)] \emph{Growth and local Lipschitz continuity in the stress.}
  \[
    0\le\varphi_D(\varepsilon,\sigma)\le\kappa\varepsilon^2+\kappa^{-1}\sigma^2+(\kappa+\kappa^{-1})R^2,
  \]
  \[
    |\varphi_D(\varepsilon,\sigma)-\varphi_D(\varepsilon,\sigma')|\le C\bigl(1+|\varepsilon|+|\sigma|+|\sigma'|\bigr)|\sigma-\sigma'|,
  \]
  with $C=C(\kappa,R)$;
\item[(c)] \emph{Dependence on the data.} If the Hausdorff distance 
$d_H(D,D')\le\eta,$ then
  \[
    (1- {\mu})\varphi_D-\frac{\eta^2}{2 {\mu}}\le\varphi_{D'}\le(1+ {\mu})\varphi_D+\frac{(1+ {\mu})\eta^2}{2 {\mu}}.
  \]
\end{enumerate}
\end{lemma}

\begin{proof}
Recall from Section~\ref{sec:relaxed} that, for fixed
$\varepsilon$, $\varphi_D(\varepsilon,\cdot)
=\Phi_D(\varepsilon,\cdot)^{**}$, where $u^{**}$
denotes the biconjugate of $u$.
We establish the relevant estimates for $\Phi_D$
and transfer them to $\varphi_D$ using the
following standard properties of the biconjugate:
\begin{equation}\label{eq:biconj:properties}
u\le v \implies u^{**}\le v^{**},
\qquad
(\gamma u+c)^{**}=\gamma u^{**}+c,
\quad \gamma>0,\ c\in\mathbb R.
 \end{equation} 

\noindent
\textbf{(a)} By \eqref{eq:Phi_D} and
$|\min_D f-\min_D g|\le\sup_D|f-g|$,
\[
\begin{aligned}
|\Phi_D(\varepsilon,\sigma)-\Phi_D(\varepsilon',\sigma)|
&\le \sup_{(e,s)\in D}
|c_{(e,s)}(\varepsilon,\sigma)
-c_{(e,s)}(\varepsilon',\sigma)| \le \frac{\kappa}{2}|\varepsilon-\varepsilon'|
(|\varepsilon|+|\varepsilon'|+2R).
\end{aligned}
\]
Writing $\Phi_D(\varepsilon',\cdot)-c
\le \Phi_D(\varepsilon,\cdot)
\le \Phi_D(\varepsilon',\cdot)+c$ with 
$c:=\kappa|\varepsilon-\varepsilon'|(|\varepsilon|+|\varepsilon'|+2R)/2,$ which is independent of $\sigma,$ and 
applying the biconjugate properties \eqref{eq:biconj:properties} yields
the same inequalities for $\varphi_D$, proving (a).

\noindent
\textbf{(b)} For every $(e,s)\in D$, the inequalities $(\varepsilon-e)^2\le2\varepsilon^2+2e^2$ and $(\sigma-s)^2\le2\sigma^2+2s^2$, together with
$|e|,|s|\le R$, give
$\Phi_D(\varepsilon,\sigma)\le c_{(e,s)}(\varepsilon,\sigma)\le\kappa\varepsilon^2+\kappa^{-1}\sigma^2+(\kappa+\kappa^{-1})R^2$. Since $\varphi_D\le\Phi_D$, the upper bound holds for $\varphi_D$, and
$\varphi_D\ge0$, since $0$ is a convex function below $\Phi_D\ge0$.

For the Lipschitz estimate, fix $\varepsilon$ and
write $u(\sigma):=\varphi_D(\varepsilon,\sigma)$. 
Since $u$ is finite and convex on $\R$,
its subdifferential is nonempty at every point.
By the growth bound,
\[
0\le u(\sigma)\le a+\kappa^{-1}\sigma^2,
\qquad
a:=\kappa\varepsilon^2+
(\kappa+\kappa^{-1})R^2.
\]
For $\sigma_0\in\R$ and
$\xi\in\partial u(\sigma_0)$, we have
\[
u(y)\ge u(\sigma_0)+\xi(y-\sigma_0),
\qquad y\in\R.
\]
Taking $y=\sigma_0\pm {r}$ for $ {r}>0$, and using $u(\sigma_0)\ge0$, we have
$$
  \pm\xi {r}\le u(\sigma_0\pm {r})-u(\sigma_0)\le u(\sigma_0\pm {r})\le a+\kappa^{-1}(|\sigma_0|+ {r})^2 {.}
$$
Hence,
$$
  |\xi|\le\frac{a}{ {r}}+\frac{(|\sigma_0|+ {r})^2}{\kappa {r}} .
$$
Choose $ {r}:=1+|\sigma_0|+\kappa|\varepsilon|+(\kappa+1)R$. 
Then $\kappa a\le {r}^2$ and
$|\sigma_0|\le {r}$, so
\[
|\xi|\le\frac{5 {r}}{\kappa}
\le C(1+|\varepsilon|+|\sigma_0|),
\qquad
C:=\frac5\kappa(1+\kappa)(R+1).
\]
Finally, for $\sigma,\sigma'\in\R$ and
$\xi'\in\partial u(\sigma')$, the subgradient
inequality and the bound above give
\[
u(\sigma')-u(\sigma)
\le-\xi'(\sigma-\sigma')
\le C(1+|\varepsilon|+|\sigma'|)
|\sigma-\sigma'|.
\]
Exchanging $\sigma$ and $\sigma'$ yields the
corresponding bound for $u(\sigma)-u(\sigma')$.
Combining the two proves the Lipschitz estimate in (b).

\noindent
\textbf{(c)} Let $d_D(z):=\min_{x\in D}|z-x|_\kappa$, so that
$\Phi_D(z)=(1/2)d_D(z)^2$ by \eqref{eq:Phi_D}.
If $d_H(D,D')\le\eta$, then for $x\in D$
nearest to $z$, there exists $x'\in D'$ with
$|x-x'|_\kappa\le\eta$. Hence
\[
d_{D'}(z)\le |z-x'|_\kappa
\le d_D(z)+\eta.
\]
Exchanging $D$ and $D'$ gives $d_D(z)\le d_{D'}(z)+\eta$.
Let $ {\mu}\in(0,1)$. By Young's inequality,
$2ab\le {\mu} a^2+ {\mu}^{-1}b^2$,
\[
d_{D'}^2\le(d_D+\eta)^2
\le(1+ {\mu})d_D^2+(1+ {\mu}^{-1})\eta^2.
\]
Exchanging $D$ and $D'$ and rearranging yields
\[
d_{D'}^2
\ge\frac{1}{1+ {\mu}}d_D^2-\frac{\eta^2}{ {\mu}}
\ge(1- {\mu})d_D^2-\frac{\eta^2}{ {\mu}}.
\]
Since $\Phi_D=(1/2)d_D^2$, we obtain
\[
(1- {\mu})\Phi_D-\frac{\eta^2}{2 {\mu}}
\le\Phi_{D'}
\le(1+ {\mu})\Phi_D
+\frac{(1+ {\mu})\eta^2}{2 {\mu}}.
\]
Applying the biconjugate properties
\eqref{eq:biconj:properties} for each fixed
$\varepsilon$, with $1\pm {\mu}>0$, proves (c).

\end{proof}


\begin{lemma}[Properties of the limiting functional]
\label{lem:limiting_functional}
\begin{enumerate}[label=(\alph*)]
    \item The functional $\mathcal F$ is continuous in the 
    strong topology and sequentially lower semicontinuous 
    in the weak topology of $L^2$.

    \item The functional $\mathcal F$ is coercive, with
    $$\mathcal F(\sigma)  \geq \frac{1}{4\kappa_{\max}}\|\sigma\|_{L^2}^2
        - \frac{TR^2}{2}\sum_{\alpha=1}^p\kappa_\alpha^{-1},
    $$  and attains its minimum on $L^2$.

    \item Allowing $D_{\alpha,n}$ to be arbitrary nonempty 
    compact sets in $[-R,R]^2$ satisfying \eqref{eq:dH}, if $\sigma_n {\wto}\sigma$ 
    in $L^2$, then
    \[
        \liminf_{n\to\infty}
        \sum_{\alpha=1}^p\int_0^T
        \varphi_{D_{\alpha,n}}
        \bigl( {\mathsf E_\alpha}(\sigma_n),\sigma_{n,\alpha}\bigr)
        \dd
        \geq \mathcal F(\sigma).
    \]
\end{enumerate}
\end{lemma}
\begin{proof}

\noindent
\textbf{(a)} For a fixed strain $\varepsilon\in L^2$, introduce the 
auxiliary functional
\[
    \mathcal F^\varepsilon(\sigma') := \sum \limits_{\alpha=1}^p 
     \int_0^T \varphi_{D_\alpha}(\varepsilon_\alpha(t),\sigma'_\alpha(t))\dd,
    \qquad \sigma'\in L^2(0,T; \R^p).
\]
The growth estimate in Lemma~\ref{lem:estimates}(b), summed over 
the elements, implies that $\mathcal F^\varepsilon$ is bounded 
on bounded subsets of $L^2$:
\begin{equation}\label{ineq:aux:supF}
    0\leq\mathcal F^\varepsilon(\sigma')
    \leq \|\varepsilon\|_{\mathsf K}^2
    +\|\sigma'\|_{\mathsf K^{-1}}^2
    +TR^2\sum_{\alpha=1}^p(\kappa_\alpha+\kappa_\alpha^{-1}).
\end{equation}
The Lipschitz estimate in Lemma~\ref{lem:estimates}(b), together with the 
Cauchy--Schwarz and Minkowski inequalities, also implies 
strong continuity. Indeed, 
\[
    |\mathcal F^\varepsilon(\sigma')
    -\mathcal F^\varepsilon(\sigma'')|
    \leq \max_{\alpha} C(\kappa_\alpha,R)
        \bigl(\sqrt{pT}+\|\varepsilon\|_{L^2}
    +\|\sigma'\|_{L^2}+\|\sigma''\|_{L^2}\bigr)
    \|\sigma'-\sigma''\|_{L^2},
\]
and $\sigma'\to\sigma''$ in $L^2$ implies the boundedness 
of $\|\sigma'\|_{L^2}$. Thus, the bracket is bounded and 
$\mathcal F^\varepsilon(\sigma')\to
\mathcal F^\varepsilon(\sigma'')$. Moreover, since 
$\varphi_{D_\alpha}( {y},\cdot)$ is convex for every $ {y\in\R}$, the functional 
$\mathcal F^\varepsilon$ is convex. Strong continuity and 
convexity imply weak lower semicontinuity.

Let now $\sigma_n {\wto}\sigma$ in $L^2$. 
By Lemma~\ref{lem:state}, the corresponding strains 
$\varepsilon_n:= {\mathsf E}(\sigma_n)$ and $\varepsilon:= {\mathsf E}(\sigma)$ 
satisfy $\varepsilon_n\to\varepsilon$ strongly in $L^2$. 
We now fix the strain in the auxiliary functional 
$\mathcal F^\varepsilon$ to be this limiting strain 
$\varepsilon= {\mathsf E}(\sigma).$ Then  $\mathcal F^\varepsilon(\sigma)=\mathcal F(\sigma)$. 
Using the estimate in Lemma~\ref{lem:estimates}(a), together with the 
Cauchy--Schwarz and Minkowski inequalities, we have
\begin{equation}\label{ineq:aux:FF}
    |\mathcal F(\sigma_n)-\mathcal F^\varepsilon(\sigma_n)|
    \leq \frac{\kappa_{\max}}{2}
    \|\varepsilon_n-\varepsilon\|_{L^2}
    \bigl(\|\varepsilon_n\|_{L^2}+\|\varepsilon\|_{L^2}
    +2R\sqrt{pT}\bigr)\to 0.
\end{equation}
Thus, by the weak lower semicontinuity of 
$\mathcal F^\varepsilon$,
\[
    \liminf_{n\to\infty}\mathcal F(\sigma_n)
    =\liminf_{n\to\infty}\mathcal F^\varepsilon(\sigma_n)
    \geq \mathcal F^\varepsilon(\sigma)
    =\mathcal F(\sigma).
\]
If, moreover, $\sigma_n\to\sigma$ strongly in $L^2$, then 
by the strong continuity of $\mathcal F^\varepsilon$,
\[
    \mathcal F(\sigma_n)-\mathcal F^\varepsilon(\sigma_n)\to 0,
    \qquad
    \mathcal F^\varepsilon(\sigma_n)
    \to\mathcal F^\varepsilon(\sigma)=\mathcal F(\sigma),
\]
which proves the strong continuity of $\mathcal F$.

\noindent
\textbf{(b)} As in the proof of Lemma~\ref{lem:lsc}(a), 
dropping the strain term and using $(a-b)^2\geq a^2/2-b^2$, 
we obtain, for each element $\alpha$,
\[
    \Phi_{D_\alpha}(\varepsilon_\alpha,\sigma_\alpha)
    \geq \frac{\sigma_\alpha^2}{4\kappa_\alpha}
    -\frac{R^2}{2\kappa_\alpha}.
\]
Since the right-hand side is convex and continuous in 
$\sigma_\alpha$,  {it coincides with its biconjugate (Fenchel--Moreau), and the monotonicity in}
\eqref{eq:biconj:properties}  {shows that} the same lower bound holds 
for $\varphi_{D_\alpha}(\varepsilon_\alpha,\sigma_\alpha)$. 
Integrating over $(0,T)$ and summing over the elements 
yields the stated coercivity estimate.
Hence, every minimizing sequence of $\mathcal F$ is 
bounded in $L^2$ and admits a weakly convergent subsequence. 
By the weak sequential lower semicontinuity established 
in (a), its weak limit minimizes $\mathcal F$.

\noindent
\textbf{(c)} Let $\sigma_n {\wto}\sigma$ in $L^2$ and 
$\varepsilon_n:= {\mathsf E}(\sigma_n)$, $\varepsilon:= {\mathsf E}(\sigma)$. 
For any $ {\mu_n}\in(0,1)$, Lemma~\ref{lem:estimates}(c) 
gives, for each element $\alpha$  {and all $y,z\in\R$},
\[
    \varphi_{D_{\alpha,n}}( {y,z})
    \geq (1- {\mu_n})\varphi_{D_\alpha}( {y,z})
    -\frac{\eta_n^2}{2 {\mu_n}}.
\]
Integrating over $(0,T)$ and summing over the elements, 
we obtain
\[
    \sum_{\alpha=1}^p\int_0^T
    \varphi_{D_{\alpha,n}}(\varepsilon_{n,\alpha},
    \sigma_{n,\alpha})\dd
    \geq \mathcal F(\sigma_n)- {\mu_n}\mathcal F(\sigma_n)
    -\frac{pT\eta_n^2}{2 {\mu_n}}.
\]
By choosing $ {\mu_n}=\eta_n+1/n$, for sufficiently large 
$n$, we have $ {\mu_n}\to0$ and 
$\eta_n^2/ {\mu_n}\leq\eta_n\to0$. 
Since $\sigma_n {\wto}\sigma$ in $L^2$, the sequence 
$(\sigma_n)$ is bounded in $L^2$. Thus, for the fixed limiting 
strain, the estimate \eqref{ineq:aux:supF} yields 
$\sup_n\mathcal F^\varepsilon(\sigma_n)<\infty$. 
The inequality in \eqref{ineq:aux:FF} implies 
$\sup_n\mathcal F(\sigma_n)<\infty$, and consequently
$ {\mu_n}\mathcal F(\sigma_n)\to0$. 
Taking the lower limit and using the weak sequential 
lower semicontinuity of $\mathcal F$ established in (a), 
we obtain
\[
    \liminf_{n\to\infty}
    \sum_{\alpha=1}^p\int_0^T
    \varphi_{D_{\alpha,n}}(\varepsilon_{n,\alpha},
    \sigma_{n,\alpha})\dd
    \geq \liminf_{n\to\infty}\mathcal F(\sigma_n)
    \geq \mathcal F(\sigma).
\]
This proves the liminf inequality.

\end{proof}


To establish convergence to the classical dynamics,
we will need the following lemma, which shows that
vanishing costs and convergence of the  {data}
to the graph of a continuous constitutive law yield
strong convergence of weakly convergent stress sequences.
Here and throughout, the classical problem refers to the
evolution problem with a prescribed constitutive law,
with the evolution equation understood in the sense of \eqref{eq:state}.

\begin{lemma}[Graph data]\label{lem:graph}
For every element $\alpha$, let $D_\alpha=\{(e,\hat s_\alpha(e)):e\in[a_\alpha,b_\alpha]\}\subset[-R,R]^2$ be the graph of a continuous $\hat s_\alpha$, and let $D_{\alpha,n}$ be as in \eqref{eq:dH}.
\begin{enumerate}[label=(\alph*)]
    \item Suppose $\sigma_n\wto\sigma$ in $L^2$, $\theta_n\in\Theta_n^\Delta$, and $\J_n^\Delta(\sigma_n,\theta_n)\to0$. Then the limiting strain $\varepsilon:= {\mathsf E}(\sigma)$ satisfies, for every $\alpha$,
    \begin{equation}\label{eq:graph:relation}
    \varepsilon_\alpha(t)\in[a_\alpha,b_\alpha],\qquad
    \sigma_\alpha(t)=\hat s_\alpha(\varepsilon_\alpha(t))
    \quad\text{for a.e. }t\in(0,T).
    \end{equation}
    Moreover, $\sigma_n\to\sigma$ strongly in $L^2$.
    \item For $\sigma\in L^2$ and $\varepsilon:= {\mathsf E}(\sigma)$, $\mathcal F(\sigma)=0$ if and only if \eqref{eq:graph:relation} holds for all elements. In particular, $\min\mathcal F=0$ if and only if the classical problem $\Lop q+B^{ {\top}}\hat s(Bq)=f$, with the initial data of \eqref{eq:state} and strains in the respective constitutive domains, admits a solution. Here $\hat s(Bq):=(\hat s_\alpha((Bq)_\alpha))_{\alpha=1}^p$.
\end{enumerate}
\end{lemma}

\begin{proof}

\textbf{(a)}  We present the estimates for a single element
and omit the index $\alpha$, with the strain and stress
denoting the corresponding components of the full strain
and stress vectors.

For each data point $(e_{n,i},s_{n,i})\in D_n$,
choose $(e'_{n,i},\hat s(e'_{n,i}))\in D$ such that
$|(e_{n,i},s_{n,i})-(e'_{n,i},\hat s(e'_{n,i}))|_\kappa\le\eta_n$.
Then
\[
|e'_{n,i}-e_{n,i}|
\le\frac{\eta_n}{\sqrt{\kappa}},
\qquad
|\hat s(e'_{n,i})-s_{n,i}|
\le\sqrt{\kappa}\,\eta_n.
\]
Since $\J_n^\Delta(\sigma_n,\theta_n)\to0$, we have
$\int_0^T\sum_i\theta_{n,i}| {\mathsf E}(\sigma_n)-e_{n,i}|^2\,\dd\to0$ and
$\|\sigma_n-s_{\theta_n}\|_{L^2}\to0$.
By Lemma~\ref{lem:state},
$ {\mathsf E}(\sigma_n)\to\varepsilon$ strongly
in $L^2$, where $\varepsilon:= {\mathsf E}(\sigma)$.
Using the triangle and Cauchy--Schwarz inequalities,
together with the first estimate above and
$\sum_i\theta_{n,i}=1$, we obtain
\[
\begin{aligned}
\int_0^T\sum_i\theta_{n,i}|e'_{n,i}-\varepsilon|^2\,\dd
&\le \frac{3T\eta_n^2}{\kappa}
+3\int_0^T\sum_i\theta_{n,i}|e_{n,i}- {\mathsf E}(\sigma_n)|^2\,\dd\\
&\quad+3\| {\mathsf E}(\sigma_n)-\varepsilon\|_{L^2}^2
\to0.
\end{aligned}
\]
Since $e'_{n,i}\in[a,b]$ and
$\operatorname{dist}(\varepsilon,[a,b])^2
\le\sum_i\theta_{n,i}|e'_{n,i}-\varepsilon|^2$,
we obtain $\varepsilon\in[a,b]$ a.e.

Since $\hat s$ is continuous on the compact interval $[a,b]$, it is uniformly continuous and bounded by $ {\hat s_{\max}}:=\max_{r\in[a,b]}|\hat s(r)|.$ Given $ {\zeta}>0$, there exists $\gamma>0$ such that $|x-y|<\gamma\implies|\hat s(x)-\hat s(y)|< {\zeta}$ for all $x,y\in[a,b]$. Since $e'_{n,i},\varepsilon\in[a,b]$ a.e., splitting the sum over indices satisfying $|e'_{n,i}-\varepsilon|<\gamma$ and $|e'_{n,i}-\varepsilon|\ge\gamma$ and applying Chebyshev's inequality gives
\[
\begin{aligned}
\int_0^T\sum_i\theta_{n,i}|\hat s(e'_{n,i})-\hat s(\varepsilon)|^2\,\dd
&\le  {\zeta}^2 T+4 {\hat s_{\max}}^2\int_0^T\sum_{|e'_{n,i}-\varepsilon|\ge\gamma}
\theta_{n,i}\,\dd\\
&\le  {\zeta}^2 T+\frac{4 {\hat s_{\max}}^2}{\gamma^2}
\int_0^T\sum_i\theta_{n,i}|e'_{n,i}-\varepsilon|^2\,\dd.
\end{aligned}
\]
Taking $\limsup_{n\to\infty}$ and then letting $ {\zeta}\to0$ yields
$\int_0^T\sum_i\theta_{n,i}|\hat s(e'_{n,i})-\hat s(\varepsilon)|^2\,\dd\to0$.
Hence, by Jensen's inequality,
$\sum_i\theta_{n,i}\hat s(e'_{n,i})\to\hat s(\varepsilon)$ in $L^2$.
Finally, using Minkowski's inequality {,} we obtain
\[
\|\sigma_n-\hat s(\varepsilon)\|_{L^2}\le
\|\sigma_n-s_{\theta_n}\|_{L^2}
+\sqrt{\kappa T}\,\eta_n
+\left\|\sum_i\theta_{n,i}\hat s(e'_{n,i})-\hat s(\varepsilon)\right\|_{L^2}
\to0.
\]
Since $\sigma_n\wto \sigma$ in $L^2$,
uniqueness of the weak limit gives
$\sigma=\hat{s}(\varepsilon)$ a.e.
Applying this argument to every element yields \eqref{eq:graph:relation}
and strong convergence of $\sigma_n$ to $\sigma$
in $L^2(0,T;\R^p)$. This proves (a).

\noindent
\textbf{(b)}
If \eqref{eq:graph:relation} holds for every element, then $(\varepsilon_\alpha,\sigma_\alpha)\in D_\alpha$ a.e., so $0\le\varphi_{D_\alpha}(\varepsilon_\alpha,\sigma_\alpha)\le\Phi_{D_\alpha}(\varepsilon_\alpha,\sigma_\alpha)=0$. Thus, $\mathcal F(\sigma)=0$.
Conversely, let $\mathcal F(\sigma)=0$. By \eqref{eq:relaxed_reduced} applied to the finite sets $D_{\alpha,n}$, there exists $\theta_n\in\Theta_n^\Delta$ such that
\[
\J_n^\Delta(\sigma,\theta_n)
=\sum_{\alpha=1}^p\int_0^T\varphi_{D_{\alpha,n}}(\varepsilon_\alpha,\sigma_\alpha)\dd
\le(1+ {\mu_n})\mathcal F(\sigma)+\frac{pT(1+ {\mu_n})\eta_n^2}{2 {\mu_n}}\to0,
\]
where we used Lemma~\ref{lem:estimates}(c) and chose $ {\mu_n}=\eta_n+1/n$ for sufficiently large $n$. Applying part (a) with $\sigma_n=\sigma$, we obtain \eqref{eq:graph:relation} for all elements.

Since $q=S(\sigma)$ satisfies \eqref{eq:state} and
$\varepsilon=Bq$, condition \eqref{eq:graph:relation}
implies that $q$ satisfies the classical constitutive law 
with the prescribed initial conditions and strain domains.
Conversely, for a classical solution with these properties,
$\sigma=\hat s(Bq)$ is in $L^2$ by  {the} boundedness of the
constitutive laws and $q=S(\sigma)$ by uniqueness of the
solution of the linear state equation.
\end{proof}

\begin{remark}[Recovery of classical solutions]
Lemma~\ref{lem:graph}(b) shows that, for  {data} sets given by continuous constitutive graphs, convexification does not introduce additional zero-cost solutions. If a classical solution exists with strains in the constitutive domains, the limiting problem therefore recovers the classical constitutive relationship. Notably, this result does not require monotonicity of the constitutive law.
\end{remark}

\begin{figure}[!htbp]
	\centering
	\includegraphics[width=\textwidth]{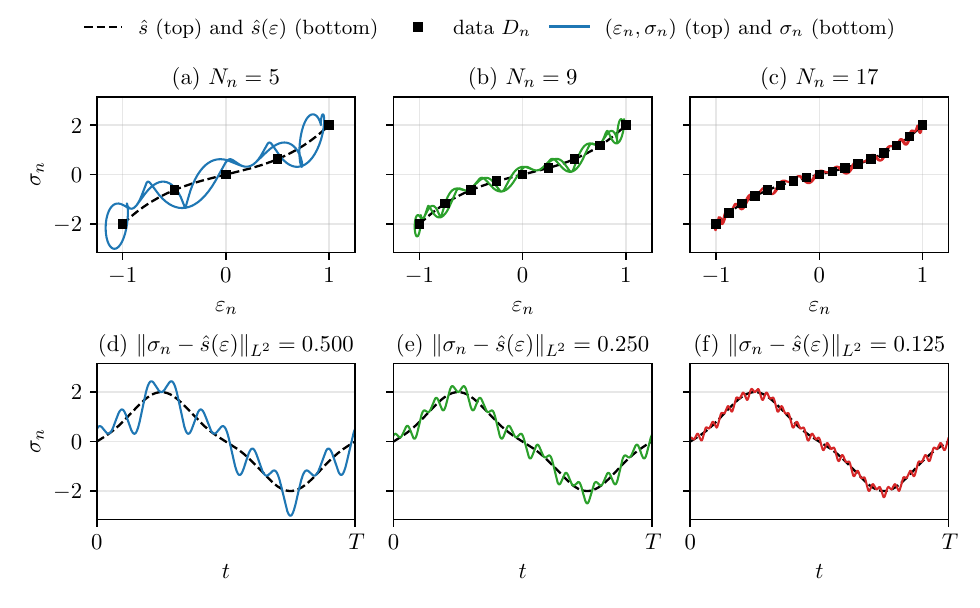}
	\caption{Illustration of Lemma~\ref{lem:graph}(a) for
the constitutive law $\hat s(e)=e+e^3$ and data sets
with $N_n=5,9,17$ points.  {(a)--(c)} The  {strain--stress} trajectories $(\varepsilon_n,\sigma_n)$ and the corresponding data sets $D_n$ (black squares).  {(d)--(f)} The stress trajectories $\sigma_n$ and the limiting stress $\hat s(\varepsilon)$, with the corresponding $L^2$ errors indicated above each panel.}
	\label{fig:graph}
\end{figure}

Figure~\ref{fig:graph} illustrates the convergence described
in Lemma~\ref{lem:graph}(a).
We consider a single element with $B=1$, $\kappa=1$, $T=1$,
and the evolution equation  {$\tfrac15\dot q+\sigma=f$}, $q(0)=0$,
with the constitutive law $\hat s(e)=e+e^3$ on $[-1,1]$.
The forcing $f$ is chosen such that $q(t)=\sin(2\pi t)$
and $\sigma=\hat s(q)$ form a classical solution.
The data sets $D_n$ consist of $N_n$ points sampled
uniformly in strain from the constitutive graph.
We construct the perturbed stresses as
$\sigma_n(t)=\sigma(t)+2 \bigl(\sin(2\pi N_n t)+\cos(4\pi N_n t)\bigr)/(
N_n-1).$ The corresponding strains $\varepsilon_n= {\mathsf E}(\sigma_n)$
are obtained by solving the state equation with the same
forcing and initial condition.
By construction, the stresses and strains converge
strongly in $L^2$, and the Hausdorff convergence of $D_n$
to $D$ ensures that the reduced relaxed costs tend to zero.
Choosing minimizing relaxed  {selections} according to \eqref{eq:relaxed_reduced}, the constructed sequence satisfies the assumptions of Lemma~\ref{lem:graph}(a).  {Here the strong convergence holds by construction; Lemma~\ref{lem:graph}(a) guarantees it for every weakly convergent sequence with vanishing relaxed costs.}

We will also use the following two basic properties of cell averages in the construction of recovery sequences. 
For each $Q\ge1$, let $(T_m)_{m=1}^Q$ be a partition of $(0,T)$ into $Q$ intervals such that
$\max_{1\le m\le Q}|T_m|\to0$ as $Q\to\infty$, 
and let $P_Qu$ be the function equal to the average
of $u$ on each $T_m$.
\begin{enumerate}[label=(P\arabic*)]
    \item For $u\in L^2(0,T)$, $\|P_Qu\|_{L^2}\le\|u\|_{L^2}$
    (Jensen), and $P_Qu\to u$ in $L^2$ as $Q\to\infty$:
    this is clear for $u\in C([0,T])$ (uniform convergence),
    and for general $u\in L^2$ by density, using
     {$\|P_Qu-u\|_{L^2}\le\|P_Q(u-v)\|_{L^2}+\|P_Qv-v\|_{L^2}+\|v-u\|_{L^2}
    \le2\|u-v\|_{L^2}+\|P_Qv-v\|_{L^2}$}.

    \item If $w\in L^2(0,T)$ has zero average on every
    cell, then for every $\psi\in L^2$,
     {$\int_0^T w\psi\dd=\int_0^T w(\psi-P_Q\psi)\dd$}, hence
    $\bigl| {\int_0^T} w\psi {\dd}\bigr|
    \le\|w\|_{L^2}\|\psi-P_Q\psi\|_{L^2}$.
\end{enumerate}

\subsection{\texorpdfstring{$\Gamma$}{Γ}-convergence with respect to switching bound and data density}\label{sec:Gamma:M:eta}

 {We first consider the limit of increasing switching bounds and dense data.}

Let $(M_n)$ be a sequence of positive switching bounds with
$M_n\to\infty.$ The rates of $M_n\to\infty$ and 
$\eta_n\to0$ are independent. For each $n$, define
\[
    \Theta^{0,1}_{M_n,n}
    :=\left\{\theta\in\Theta^{0,1}_n:
    I_\theta(\tau)\leq M_n\omega(\tau)
    \text{ for all }\tau\in(0,T)\right\}.
\]
We then introduce the reduced functional
\[
    \mathcal F_n(\sigma)
    :=\min_{\theta\in\Theta^{0,1}_{M_n,n}}
    \J_n(\sigma,\theta),
    \qquad \sigma\in L^2.
\]
For every $\sigma\in L^2$, the minimum defining
$\mathcal F_n(\sigma)$ is attained by
Lemma~\ref{lem:compactTheta}(c) and
Lemma~\ref{lem:lsc}(c). Moreover, by Theorem~\ref{thm:existence}, $\mathcal F_n$
attains its minimum on $L^2$ for every $n.$

The following theorem establishes the $\Gamma$-convergence
of $\mathcal F_n$ to $\mathcal F$ in the weak $L^2$ topology
and the convergence of their minima and minimizers.

\begin{theorem}[$\Gamma$-convergence]\label{thm:Gamma:1}
\begin{enumerate}
\item[(a)] $\mathcal F_n$ $\Gamma$-converges to $\mathcal F$  in the weak $L^2$ topology. Moreover, 
\[
    \min_{\sigma\in L^2}\mathcal F_n(\sigma)  \to \min_{\sigma\in L^2}\mathcal F(\sigma),
\]
and every weak cluster point $\sigma^*$ of minimizers $\sigma_n$ of $\mathcal F_n$ minimizes $\mathcal F$, with $ {\mathsf E}(\sigma_n)\to {\mathsf E}(\sigma^*)$ in $L^2$ along the subsequence.
 
\item[(b)] If each $D_\alpha$ is the graph of a continuous function
$\hat s_\alpha:[a_\alpha,b_\alpha]\to\R$ and the classical problem $\Lop q+B^{ {\top}}\hat s(Bq)=f,$
 with the prescribed initial data and strains in the corresponding intervals $[a_\alpha,b_\alpha],$
admits a unique solution with stress $\hat\sigma$,
then any sequence of minimizers $\sigma_n$ of $\mathcal F_n$ satisfies
$\sigma_n\to\hat\sigma$ strongly in $L^2$ and
 {$S(\sigma_n)-S(\hat\sigma)\to0$ in $H^k(0,T;\R^d)$}.
\end{enumerate}
\end{theorem}

\begin{proof}
Throughout the proof, we derive elementwise estimates
where convenient, omitting the index $\alpha$ in such
estimates. The corresponding estimates for the functionals
are obtained by summing over the elements.

\noindent
\textbf{(a.1) Liminf inequality.}
First, we show that any $\sigma_n\wto\sigma$ in $L^2$
yields $\mathcal F(\sigma)\leq\liminf_n  {\mathcal F_n}(\sigma_n).$
By Lemma~\ref{lem:state}, the corresponding strains
$\varepsilon_n:= {\mathsf E}(\sigma_n)$ and $\varepsilon:= {\mathsf E}(\sigma)$
satisfy $\varepsilon_n\to\varepsilon$ strongly in $L^2.$
By the definition of $\mathcal F_n$,
\[
     {\mathcal F_n}(\sigma_n)
    \geq \sum_{\alpha=1}^p\int_0^T
    \Phi_{D_{\alpha,n}}(\varepsilon_{n,\alpha},\sigma_{n,\alpha})\dd
    \geq \sum_{\alpha=1}^p\int_0^T
    \varphi_{D_{\alpha,n}}(\varepsilon_{n,\alpha},\sigma_{n,\alpha})\dd.
\]
The first inequality follows from the definition of $\Phi_{D_{\alpha,n}}$ 
as the minimum distance cost over the data set $D_{\alpha,n}$, while the 
second follows from $\varphi_{D_{\alpha,n}}\leq\Phi_{D_{\alpha,n}}$ by convexification. Taking the lower limit as $n\to \infty$ and using Lemma~\ref{lem:limiting_functional}(c), we   
obtain $\liminf_{n\to\infty} {\mathcal F_n}(\sigma_n)\geq\mathcal F(\sigma).$


\noindent
\textbf{(a.2) Recovery sequence.}
Second, we prove the existence of a recovery sequence,
i.e., for every $\sigma\in L^2$, there exists a sequence
$\sigma_n\wto\sigma$ in $L^2$ such that
$\limsup_{n\to\infty} {\mathcal F_n}(\sigma_n)\leq\mathcal F(\sigma).$
We first construct the recovery sequence and the
corresponding  {selections}, and then establish the limsup
inequality.

Fix $\sigma\in L^2$ and let $\varepsilon:= {\mathsf E}(\sigma)$,
see Lemma~\ref{lem:state}.
For sufficiently large $n$, let
$Q_n:=\lfloor c_\omega M_n/(4p)\rfloor$,
and divide $(0,T)$ into $Q_n$ equal intervals $T_m$,
$m=1,\ldots,Q_n.$
Since $M_n\to\infty$, we have $Q_n\to\infty$ and
$|T_m|\to0.$

Next, let $\bar\varepsilon_n:=P_{Q_n}\varepsilon$ and
$\bar\sigma_n:=P_{Q_n}\sigma$ denote the piecewise constant
cell averages. By (P1), $\bar\varepsilon_n\to\varepsilon$
and $\bar\sigma_n\to\sigma$ strongly in $L^2.$

We proceed with  {the construction of the recovery sequence} for each element, 
independently on the common partition $(T_m)$.
For simplicity, we omit the element index $\alpha$.
Recall that for any  {weight vector $\vartheta\in\Delta_{N_n}$},
the corresponding data strain and stress are
$$
 {e_\vartheta:=\sum_{i=1}^{N_n}\vartheta_i e_i,\qquad
s_\vartheta:=\sum_{i=1}^{N_n}\vartheta_i s_i.}
$$
On each cell $T_m$, let $\vartheta_n\in\Delta_{N_n}$
be a minimizer in the representation of
$\varphi_{D_n}(\bar\varepsilon_n,\bar\sigma_n)$
given by Lemma~\ref{lem:envelope}.
Denoting the mixture cost by $ {\mathcal B_n}$, we have
$$
 {\mathcal B_n}(\vartheta;e,s):=
\frac12\left(
\kappa\sum_{i=1}^{N_n}\vartheta_i(e-e_i)^2
+\kappa^{-1}(s-s_\vartheta)^2
\right), \quad 
 {\mathcal B_n}(\vartheta_n;\bar\varepsilon_n,\bar\sigma_n)
=\varphi_{D_n}(\bar\varepsilon_n,\bar\sigma_n)
\ \text{a.e. on }(0,T).
$$
Moreover, by Lemma~\ref{lem:envelope}, $\vartheta_n$
can be chosen with at most two nonzero weights.
Thus, on $T_m$,
$$
\vartheta_n(t)=\lambda_m\delta_{i_m}
+(1-\lambda_m)\delta_{j_m},
\qquad \lambda_m\in[0,1],
$$
where the selected indices and weights may differ
between cells.
Next, we construct a binary  {selection} $\theta_n$ as
a time laminate of the optimal mixture $\vartheta_n$,
replacing the convex combination of two data points
by successive selections with the corresponding time
fractions.
In particular, we split each cell $T_m$ into two
consecutive subintervals $T_m^1$ and $T_m^2$, with
$$
|T_m^1|=\lambda_m|T_m|,\qquad
|T_m^2|=(1-\lambda_m)|T_m|,
$$
and define $\theta_n=\delta_{i_m}$ on $T_m^1$ and
$\theta_n=\delta_{j_m}$ on $T_m^2.$ 
Intervals of zero length are omitted.
By construction, the laminate and the mixture have
identical cell averages
$$
\int_{T_m}\theta_n(t)\dd
=\int_{T_m}\vartheta_n(t)\dd,
$$
and, consequently,
$$
\int_{T_m}(e_{\theta_n}-e_{\vartheta_n})\dd=0,
\qquad
\int_{T_m}(s_{\theta_n}-s_{\vartheta_n})\dd=0.
$$

Combining the  {selections} constructed for all elements,
we next verify that $\theta_n$ is admissible.
There is at most one switch within each cell and one
at each cell boundary, hence at most $2Q_n$ switches
for each element and $2pQ_n$ switches in total.
As established in Section~\ref{sec:prelim}, a binary  {selection} with
 {$\nu$} switches satisfies $I_\theta(\tau)\leq 2 {\nu}\tau.$
Therefore, for sufficiently large $n$ and every
$\tau\in(0,T)$,
$$
I_{\theta_n}(\tau)
\leq4pQ_n\tau
\leq c_\omega M_n\tau
\leq M_n\omega(\tau),
$$
where $c_\omega=\inf_{0<\tau<T}\omega(\tau)/\tau>0.$
Thus, $\theta_n\in\Theta_{M_n,n}^{0,1}.$ 
 {For} $\omega(\tau)=\tau^\beta$ with
$0<\beta\le1$, we have $c_\omega=T^{\beta-1}>0$,
so the construction applies. 
For $\beta>1$, however, $c_\omega=0$ {, which is excluded by \eqref{eq:omega}; as noted in Remark~\ref{rem:omega}}, only constant binary  {selections}  {would then be} admissible.

Finally, define the recovery stress elementwise by
\[
\sigma_n:=\sigma-s_{\vartheta_n}+s_{\theta_n},
\]
so that $\sigma_n-s_{\theta_n}=\sigma-s_{\vartheta_n}.$
The perturbation $w_n:=s_{\theta_n}-s_{\vartheta_n}$ satisfies $|w_n|\le2R$ and has zero average on every cell. Thus, by (P2), for every $\psi\in L^2(0,T)$,
\[
\left|\int_0^T(\sigma_n-\sigma)\psi\,\dd \right|
\le2R\sqrt T\,\|\psi-P_{Q_n}\psi\|_{L^2}\to0,
\]
where the convergence follows from (P1).
Applying this to all elements yields $\sigma_n {\wto}\sigma$ in $L^2(0,T;\R^p)$. By Lemma~\ref{lem:state}, the corresponding strains $\varepsilon_n:= {\mathsf E}(\sigma_n)$ satisfy $\varepsilon_n\to\varepsilon$ strongly in $L^2$.

\begin{figure}[!htbp]
	\centering
	\includegraphics[width=\textwidth]{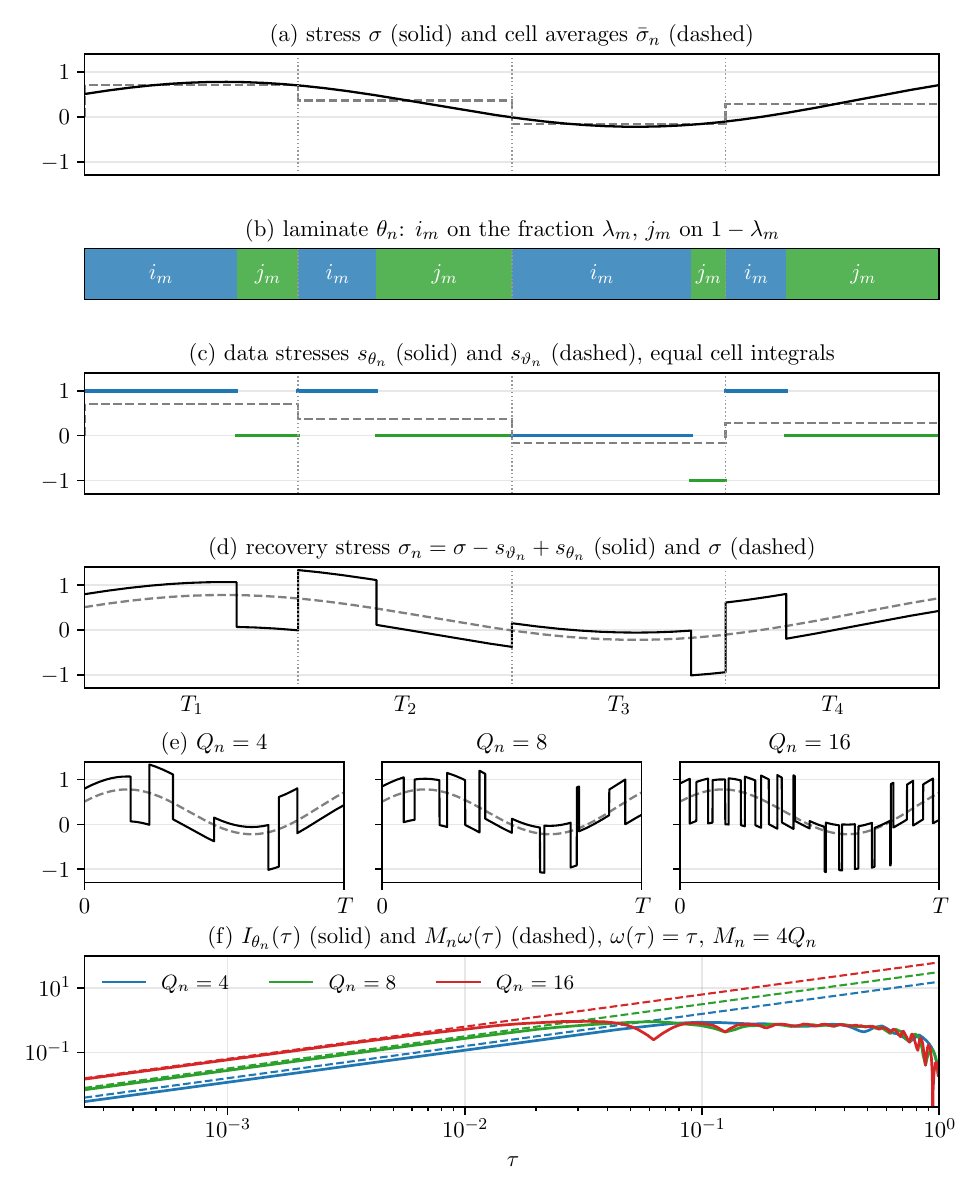}
	\caption{Construction of the recovery sequence (schematic): (a)--(d) for $Q_n=4$ cells; (e) refinement, $Q_n=4$, $8$, $16$; (f) budget check.}
	\label{fig:recovery}
\end{figure}

Figure~\ref{fig:recovery} shows the construction schematically, with the fixed data stresses $\{-1,0,1\}$ in all panels ($D_n=D$), so only the refinement of the cells is shown; panels (a)--(d) show the cell averages, the laminate, the binary and mixed data stresses, and the recovery stress for $Q_n=4$ cells. In the proof, the two-point mixtures are chosen at the cell averages $(\bar\varepsilon_n,\bar\sigma_n)$  of strain and stress; in the figure, the weights are chosen from the stress alone, to reproduce $\bar\sigma$. Panel (e) repeats the construction for $Q_n=4$, $8$, $16$: the perturbation oscillates faster with the same amplitude, so $\sigma_n {\wto}\sigma$ weakly but not strongly. Panel (f) compares the translation integral of the laminate (solid) with the budget $M_n\omega(\tau)$ (dashed), for $\omega(\tau)=\tau$ and the sufficient budget $M_n=4Q_n$ for one element: for small $\tau$ the integral grows like $2\tau$ times the number of switches, for larger $\tau$ it need not be linear and tends to zero as $\tau\to T$, and it stays below the budget for every $\tau$.

We now estimate the cost of the constructed recovery sequence.
First, since $\theta_n\in\Theta^{0,1}_{M_n,n}$, the definition of $\mathcal F_n$ 
gives
\[
    \mathcal F_n(\sigma_n)
    \overset{\text{(i)}}{\leq} \J_n(\sigma_n,\theta_n)= \sum\limits_{\alpha=1}^p
    \int_0^T  {c_{x_{\alpha,\theta_n}}}( {\varepsilon_{n,\alpha}}, {\sigma_{n,\alpha}})\,\dd {,}
\]
 {where $c_x$ is the cost \eqref{eq:Phi_D} with $\kappa=\kappa_\alpha$.} We next estimate the contributions to $\J_n(\sigma_n,\theta_n)$
elementwise, omitting the index $\alpha$ for simplicity.
With the four error terms $ {E_n^{\mathrm{str}}}$,
$ {E_n^{\mathrm{lam}}}$, $ {E_n^{\mathrm{avg}}}$ and
$ {E_n^{\mathrm{env}}}$ defined below, we obtain
\[
\begin{aligned}
\int_0^T c_{x_{\theta_n}}(\varepsilon_n,\sigma_n)\,\dd
&\overset{\text{(ii)}}{\le}
\int_0^T c_{x_{\theta_n}}(\varepsilon,\sigma_n)\,\dd 
+ {E_n^{\mathrm{str}}}\\
&\overset{\text{(iii)}}{\le}
\int_0^T  {\mathcal B_n}(\vartheta_n;\varepsilon,\sigma)\,\dd
+ {E_n^{\mathrm{str}}}+ {E_n^{\mathrm{lam}}}\\
&\overset{\text{(iv)}}{=}
\int_0^T\varphi_{D_n}(\bar\varepsilon_n,\bar\sigma_n)\,\dd
+ {E_n^{\mathrm{str}}}+ {E_n^{\mathrm{lam}}}+ {E_n^{\mathrm{avg}}}\\ 
&\overset{\text{(v)}}{\le}
\int_0^T\varphi_{D_n}(\varepsilon,\sigma)\,\dd +E_n,
\end{aligned}
\]
where
$E_n:= {E_n^{\mathrm{str}}}+ {E_n^{\mathrm{lam}}}
+ {E_n^{\mathrm{avg}}}+ {E_n^{\mathrm{env}}}.$
All integrals above are finite since
$\varepsilon,\varepsilon_n,\sigma,\sigma_n\in L^2(0,T)$,
the data sets are uniformly bounded by $R$, and
$\varphi_{D_n}$ satisfies the growth estimate of
Lemma~\ref{lem:estimates}(b).
Below we justify the elementwise estimates (ii)--(v)
and show that $E_n\to0$.

\noindent
(ii) Using $|e_{\theta_n}|\le R$ and the identity
\[
(\varepsilon_n-e_{\theta_n})^2
-(\varepsilon-e_{\theta_n})^2
=(\varepsilon_n-\varepsilon)
(\varepsilon_n+\varepsilon-2e_{\theta_n}),
\]
together with the Cauchy--Schwarz and Minkowski inequalities, we obtain
\[
\begin{aligned}
&\left|
\int_0^T c_{x_{\theta_n}}(\varepsilon_n,\sigma_n)\,\dd 
-\int_0^T c_{x_{\theta_n}}(\varepsilon,\sigma_n)\,\dd 
\right|\\
&\qquad\le
\frac{\kappa}{2}\|\varepsilon_n-\varepsilon\|_{L^2}
\left(\|\varepsilon_n\|_{L^2}
+\|\varepsilon\|_{L^2}+2R\sqrt T\right)
=: {E_n^{\mathrm{str}}}\to0,
\end{aligned}
\]
since $\varepsilon_n\to\varepsilon$ strongly in $L^2$.

\noindent
(iii) By construction,
$\sigma_n-s_{\theta_n}=\sigma-s_{\vartheta_n}$,
so the stress terms of
$c_{x_{\theta_n}}(\varepsilon,\sigma_n)$ and
$ {\mathcal B_n}(\vartheta_n;\varepsilon,\sigma)$ coincide.
For the strain terms, since $\theta_n$ is binary,
$e_{\theta_n}^2=\sum_i\theta_{n,i}e_i^2$.
The cell-average identity for the  {selections} therefore gives
$$
\int_{T_m}e_{\theta_n}^2\,\dd
=\int_{T_m}\sum_i\theta_{n,i}e_i^2\,\dd =\int_{T_m}\sum_i\vartheta_{n,i}e_i^2\,\dd.
$$
Expanding the squared strain mismatches and using
$\int_{T_m}\bar\varepsilon_n(e_{\theta_n}-e_{\vartheta_n})\,\dd =0$,
we obtain
$$
\int_{T_m}
\left( (\varepsilon-e_{\theta_n})^2 -\sum_i\vartheta_{n,i}(\varepsilon-e_i)^2
\right)\,\dd =-2\int_{T_m} \varepsilon(e_{\theta_n}-e_{\vartheta_n})\,\dd
=-2\int_{T_m} (\varepsilon-\bar\varepsilon_n)
(e_{\theta_n}-e_{\vartheta_n})\,\dd.
$$
Summing over the cells, using
$|e_{\theta_n}-e_{\vartheta_n}|\le2R$,
and applying  {the} Cauchy--Schwarz inequality yields
\[
 {E_n^{\mathrm{lam}}}
:=2\kappa R\sqrt T\,
\|\varepsilon-\bar\varepsilon_n\|_{L^2}\to0.
\]

\noindent
(iv) Since for any $u\in L^2,$ $\bar u_n:=P_{Q_n}u$ is constant on each cell $T_m$ and
$\int_{T_m}(u-\bar u_n)\,\dd=0$, we have
\[
\int_{T_m}(u-c)^2\,\dd
=\int_{T_m}(u-\bar u_n)^2\,\dd
+|T_m|(\bar u_n-c)^2
\]
for any constant $c$ on $T_m.$
Applying this identity to the strain term ($u=\varepsilon$ and $c = e_i$) and  {the} stress term ($u=\sigma$ and $c=s_{\vartheta_n}$) of $ {\mathcal B_n}$  gives
\[
\int_{T_m} {\mathcal B_n}(\vartheta_n;\varepsilon,\sigma)\,\dd =|T_m|  {\mathcal B_n}(\vartheta_n;\bar\varepsilon_n,\bar\sigma_n)
+\frac12\left( \kappa\int_{T_m}(\varepsilon-\bar\varepsilon_n)^2\,\dd
+\kappa^{-1}\int_{T_m}(\sigma-\bar\sigma_n)^2\,\dd
\right).
\]
Here we also used that $\vartheta_n$ is constant on each cell and $\sum_i\vartheta_{n,i}=1$.
Summing over the cells and using the optimality condition $ {\mathcal B_n}(\vartheta_n;\bar\varepsilon_n,\bar\sigma_n)
=\varphi_{D_n}(\bar\varepsilon_n,\bar\sigma_n)$, we obtain
\[
\int_0^T  {\mathcal B_n}(\vartheta_n;\varepsilon,\sigma)\,\dd
=\int_0^T\varphi_{D_n} (\bar\varepsilon_n,\bar\sigma_n)\,\dd +
\frac12\left(\kappa\|\varepsilon-\bar\varepsilon_n\|_{L^2}^2
+\kappa^{-1}\|\sigma-\bar\sigma_n\|_{L^2}^2
\right).
\]
Denoting the last term by $ {E_n^{\mathrm{avg}}}$, we have $ {E_n^{\mathrm{avg}}}\to0$ by (P1), which completes the justification of (iv).

\noindent
(v) To replace the cell averages by the original functions, we first use the triangle inequality
\[
\Big|\varphi_{D_n}(\bar\varepsilon_n,\bar\sigma_n)
-\varphi_{D_n}(\varepsilon,\sigma)\Big|
\le \Big|\varphi_{D_n}(\bar\varepsilon_n,\bar\sigma_n)
-\varphi_{D_n}(\varepsilon,\bar\sigma_n)\Big|
+ \Big|\varphi_{D_n}(\varepsilon,\bar\sigma_n)
-\varphi_{D_n}(\varepsilon,\sigma)\Big|.
\]
Applying Lemma~\ref{lem:estimates}(a) to the first difference
and Lemma~\ref{lem:estimates}(b) to the second gives
\[
\Big|\varphi_{D_n}(\bar\varepsilon_n,\bar\sigma_n)
-\varphi_{D_n}(\varepsilon,\sigma)\Big|
\le\frac{\kappa}{2} |\bar\varepsilon_n-\varepsilon|
\left(|\bar\varepsilon_n|+|\varepsilon|+2R\right)
+C\left(1+|\varepsilon|+|\bar\sigma_n|+|\sigma|\right)
|\bar\sigma_n-\sigma|,
\]
where $C=C(\kappa,R)$ is independent of $n.$
Integrating over $(0,T)$, applying the Cauchy--Schwarz and Minkowski inequalities, and using the norm bounds $\|\bar\varepsilon_n\|_{L^2}\le\|\varepsilon\|_{L^2}$
and $\|\bar\sigma_n\|_{L^2}\le\|\sigma\|_{L^2}$ from (P1),
we obtain
\[
\left|
\int_0^T\varphi_{D_n}(\bar\varepsilon_n,\bar\sigma_n)\,\dd
-\int_0^T\varphi_{D_n}(\varepsilon,\sigma)\,\dd
\right|\le  {E_n^{\mathrm{env}}},
\]
where 
$$
 {E_n^{\mathrm{env}}}:=
\kappa\left(\|\varepsilon\|_{L^2}+R\sqrt T\right)
\|\bar\varepsilon_n-\varepsilon\|_{L^2}
+C\left(\sqrt T+\|\varepsilon\|_{L^2}
+2\|\sigma\|_{L^2}\right) \|\bar\sigma_n- \sigma\|_{L^2} \to 0.
$$

Thus, all four error terms tend to zero for each element. Summing the estimates (ii)--(v) over the elements and using (i), we obtain
\begin{equation}\label{ineq:recovery:1}
\mathcal F_n(\sigma_n)
\le\sum_{\alpha=1}^p\int_0^T\varphi_{D_{\alpha,n}}(\varepsilon_\alpha,\sigma_\alpha)\dd+\sum_{\alpha=1}^p E_{n,\alpha},
\qquad E_{n,\alpha}\to0.
\end{equation}
The constants in the four error estimates are independent of the number of data points \(N_n\), since \(D_n\subset[-R,R]^2\) uniformly in \(n\).
Applying Lemma~\ref{lem:estimates}(c) with
$D'=D_n$ and $\eta=\eta_n\to0$,
yields, for any $ {\mu_n}\in(0,1)$  {and all $y,z\in\R$},
\[
\varphi_{D_n}( {y,z})
\le (1+ {\mu_n})\varphi_D( {y,z})
+\frac{(1+ {\mu_n})\eta_n^2}{2 {\mu_n}}.
\]
Combining this with \eqref{ineq:recovery:1}, we have
\[
\mathcal F_n(\sigma_n)
\le (1+ {\mu_n})\mathcal F(\sigma)
+\frac{p(1+ {\mu_n})T\eta_n^2}{2 {\mu_n}}
+\sum_{\alpha=1}^p E_{n,\alpha}.
\]
Choose $ {\mu_n}=\eta_n+1/n$ for sufficiently large $n$.
Then $ {\mu_n}\to0$ and $\eta_n^2/ {\mu_n}\to0$.
Since $\sum_{\alpha=1}^p E_{n,\alpha}\to0$ and $\mathcal F(\sigma)<\infty$, taking the upper limit gives
\[
\limsup_{n\to\infty}\mathcal F_n(\sigma_n)
\le\mathcal F(\sigma).
\]
This proves the recovery-sequence inequality.

\noindent
\textbf{(a.3) Convergence of minima and minimizers.} 
Finally, by Lemma~\ref{lem:lsc}(a),
\[
\mathcal F_n(\sigma)\ge\frac{1}{4\kappa_{\max}}\|\sigma\|_{L^2}^2-C_R,
\qquad C_R:=\frac{TR^2}{2}\sum_{\alpha=1}^p\kappa_\alpha^{-1},
\]
with constants independent of $n$. Hence, for $ {c}\ge0$, every sublevel set $\{\sigma:\,\mathcal F_n(\sigma)\le  {c}\}$ lies in the ball of $L^2$ of radius $\bigl(4\kappa_{\max}( {c}+C_R)\bigr)^{1/2}$, independent of $n$.

Since $L^2$ is reflexive, these balls are weakly compact, and
$(\mathcal F_n)$ is equicoercive in the weak topology.
Moreover, since $L^2$ is a separable Hilbert space,
its weak topology is metrizable on bounded sets.
Thus, by the fundamental theorem of $\Gamma$-convergence
in metric spaces \cite{Braides2002,DalMaso1993},
the sequential weak $\Gamma$-convergence established above,
together with equicoercivity, implies that $\mathcal F$
attains its minimum (as also established independently in 
Lemma~\ref{lem:limiting_functional}(b))  and 
\[
\min_{\sigma\in L^2}\mathcal F_n(\sigma)
\to\min_{\sigma\in L^2}\mathcal F(\sigma),
\]
where the minima of $\mathcal F_n$ are attained by
Theorem~\ref{thm:existence}. 
Moreover, every weak cluster point $\sigma^*$ of minimizers
$\sigma_n$ of $\mathcal F_n$ minimizes $\mathcal F$.
Along the corresponding subsequence, $ {\mathsf E}(\sigma_n)\to {\mathsf E}(\sigma^*)$ strongly in $L^2$ by Lemma~\ref{lem:state}. This completes part~(a).

\noindent
\textbf{(b)} Let $\sigma_n$ be any sequence of minimizers of $\mathcal F_n$. By Lemma~\ref{lem:graph}(b), the assumed classical solution gives $\min\mathcal F=0$, so  {part (a)} gives $\min\mathcal F_n\to0$. 
Since the minimum defining $\mathcal F_n(\sigma_n)$ is attained, there exists $\theta_n\in\Theta^{0,1}_{M_n,n}$ such that
$$
\J_n(\sigma_n,\theta_n)=\mathcal F_n(\sigma_n)\to0.
$$
By the equicoercivity of $(\mathcal F_n)$ established in
the proof of (a.3), every subsequence of $(\sigma_n)$
admits a further subsequence converging weakly in $L^2$
to some $\sigma^*.$ Since $\J_n=\J_n^\Delta$ on binary
selections and $\J_n(\sigma_n,\theta_n)\to0$,
Lemma~\ref{lem:graph}(a) implies that this convergence
is strong and  {that $\sigma^*$ satisfies the graph relation \eqref{eq:graph:relation}, so that, as in the proof of Lemma~\ref{lem:graph}(b), $\sigma^*$ is the stress of a classical
solution}.

Along the corresponding subsequence, $S(\sigma_n)-S(\sigma^*)
=S_0(\sigma_n-\sigma^*)\to0\quad\text{in }H^k,$ since $S_0:L^2\to H^k$ is bounded (Lemma~\ref{lem:state}). If the classical solution is unique, with stress $\hat\sigma$,
the above convergence holds for the whole sequence, with
$\sigma^*=\hat\sigma$.
\end{proof}

For fixed finite data, Theorem~\ref{thm:Gamma:1}(a), together with \eqref{eq:relaxed_reduced} and Theorem~\ref{thm:relaxedexist}, yields
\[
\lim_{n\to\infty}\min_{\sigma\in L^2}\mathcal F_n(\sigma)
=\min_{\sigma\in L^2}\mathcal F(\sigma)
=\inf_{\sigma\in L^2}\Jmin(\sigma).
\]
Thus, although the switching constraint may increase the optimal value of the original problem, this difference vanishes as the switching bound tends to infinity.

Theorem~\ref{thm:Gamma:1} establishes the variational
convergence of the reduced functionals $\mathcal F_n$,
obtained by minimizing over the selections.
It therefore concerns the convergence of stresses and
does not characterize the convergence of the corresponding
selections $\theta_n.$

\begin{remark}[Convergence of the relaxed problems]
Consider the counterpart of $\mathcal F$ associated with
the finite data sets $D_{\alpha,n}$, denoted by
\[
    \mathcal F_n^\Delta(\sigma)
    :=\sum_{\alpha=1}^p\int_0^T
    \varphi_{D_{\alpha,n}}( {\mathsf E_\alpha}(\sigma),
    \sigma_\alpha)\,\dd
    =\min_{\theta\in\Theta_n^\Delta} {\J_n^\Delta}(\sigma,\theta).
\]
Then $\mathcal F_n^\Delta$ also $\Gamma$-converges to
$\mathcal F$ in the weak topology of $L^2$.
The liminf inequality follows from
Lemma~\ref{lem:limiting_functional}(c), while
Lemma~\ref{lem:estimates}(c) yields the limsup inequality
with the constant recovery sequence $\sigma_n=\sigma$.
The conclusions of Theorem~\ref{thm:Gamma:1} concerning
the convergence of minima and minimizers carry over
to $\mathcal F_n^\Delta$ by the same arguments.
\end{remark}

\subsection{\texorpdfstring{$\Gamma$}{Γ}-convergence with respect to partition 
refinement}\label{sec:partition}

For a fixed selection $\theta$, both $\J$ and $\J^\Delta$
are coercive, strictly convex quadratic functionals of the
stress. Thus, the stress minimization can be treated in the
continuous setting, while the selection variable is
discretized. In this section, we investigate the variational
consistency of this approximation under partition refinement
for both the binary and relaxed formulations.

For $L\in\mathbb N$ and $h:=T/L$, let 
$I_\ell:=((\ell-1)h,\ell h]$, $\ell=1,\dots,L$.
Let $\Theta^\Delta_h$ be the selections in $\Theta^\Delta$ 
that are constant on every cell $I_\ell$, and 
$\Theta^{0,1}_h:=\Theta^\Delta_h\cap\Theta^{0,1}$ 
the corresponding binary selections. Only the selection is 
discretized; the stress remains in $L^2(0,T;\R^p)$.

A selection in $\Theta^{0,1}_h$ switches at most $L-1$ 
times per element. Hence, by the estimate in 
Section~\ref{sec:prelim}, 
$$
    I_\theta(\tau)\leq 2p(L-1)\tau,
    \qquad\forall\tau\in(0,T).
$$
Since $\omega(\tau)\geq c_\omega\tau$, for $L\geq 2$ 
we obtain $ \Theta^{0,1}_h\subseteq\Theta^{0,1}_{M_h},$ $M_h:=2p(L-1)/c_\omega.$
Unlike $\Theta^{0,1}_{M_h}$, the set $\Theta^{0,1}_h$
restricts the switching times to the partition nodes and
therefore admits only finitely many switches for each
fixed $h>0.$ As $h\to0$, both the maximum admissible
number of switches and the switching bound $M_h$
tend to infinity.

Let $L_n\to\infty$ as $n\to\infty$, set $h_n:=T/L_n$, and let $\Theta^\Delta_{h_n,n}$ and $\Theta^{0,1}_{h_n,n}$ be the corresponding sets of piecewise constant selections
associated with the data sets $D_{\alpha,n}$. The rates of $h_n\to0$ and $\eta_n\to0$  in \eqref{eq:dH} are assumed independent.

The reduced functionals are defined for $\sigma\in L^2(0,T;\R^p)$ as
\begin{equation}\label{eq:Gh}
    \mathcal G^\Delta_n(\sigma):=
    \min_{\theta\in\Theta^\Delta_{h_n,n}}\J^\Delta_n(\sigma,\theta),
    \qquad
    \mathcal G^{0,1}_n(\sigma):=
    \min_{\theta\in\Theta^{0,1}_{h_n,n}}\J_n(\sigma,\theta).
\end{equation}
Since $\Theta^{0,1}_{h_n,n}\subseteq\Theta^\Delta_{h_n,n}$ and
$\J^\Delta_n=\J_n$ on binary selections, we have
$\mathcal G^\Delta_n\leq\mathcal G^{0,1}_n$.
The sets $\Theta^\Delta_{h_n,n}$ and $\Theta^{0,1}_{h_n,n}$
are compact in the strong $L^1$ topology, since they can be
identified with finite Cartesian products of simplices
and sets of simplex vertices, respectively. By
Lemmas~\ref{lem:relaxedproperties}(b) and~\ref{lem:lsc}(c),
both minima in \eqref{eq:Gh} are attained for every $\sigma\in L^2$.
Moreover, both reduced functionals attain their minima on $L^2$,
by coercivity (Lemmas~\ref{lem:relaxedproperties}(a) and~\ref{lem:lsc}(a)), strong $L^1$ compactness of the selection sets and the lower semicontinuity in Lemmas~\ref{lem:relaxedproperties}(c) and~\ref{lem:lsc}(d), respectively.


\begin{theorem}[$\Gamma$-convergence under partition refinement]
\label{thm:Gamma:2}
\begin{enumerate}
    \item[(a)] Both $\mathcal G^{0,1}_n$ and 
    $\mathcal G^\Delta_n$ $\Gamma$-converge to $\mathcal F$ with respect to the weak topology of $L^2$. Moreover,
    $$
        \min\mathcal G^{0,1}_n\to\min \mathcal F,
        \qquad
        \min\mathcal G^\Delta_n\to\min \mathcal F,
    $$
    and consequently, $ \min\mathcal G^{0,1}_n-\min\mathcal G^\Delta_n\to 0. $
    Every weak cluster point $\sigma^*$ of minimizers 
    $\sigma_n$ of either functional minimizes $\mathcal F$, with
    $ {\mathsf E}(\sigma_n)\to {\mathsf E}(\sigma^*)$ in 
    $L^2$ along the corresponding subsequence.

\item[(b)] Under the graph data assumptions of Lemma~\ref{lem:graph},
if the classical problem in Theorem~\ref{thm:Gamma:1}(b), with the prescribed initial data and strain domains, admits a unique solution with stress $ {\hat\sigma}$, then any sequence of minimizers $\sigma_n$ of
either functional satisfies $\sigma_n\to {\hat\sigma}$ strongly
in $L^2$ and  {$S(\sigma_n)-S(\hat\sigma)\to0$ in $H^k(0,T;\R^d)$}.
\end{enumerate}
\end{theorem}

\begin{proof}
The proof follows the structure of the proof of
Theorem~\ref{thm:Gamma:1}. Since
$\mathcal G^\Delta_n\leq\mathcal G^{0,1}_n$,
it suffices to establish the liminf inequality for
$\mathcal G^\Delta_n$ in (a.1) and construct a recovery
sequence for $\mathcal G^{0,1}_n$ in (a.2).
The corresponding inequalities for the other family
follow immediately.

As in the proof of Theorem~\ref{thm:Gamma:1}, most of the
estimates are obtained elementwise, and the index $\alpha$
is often omitted for simplicity.

\noindent
\textbf{(a.1) Liminf inequality.}  Let $\sigma_n\wto\sigma$ in $L^2$.
By Lemma~\ref{lem:state}, the strains $\varepsilon_n:= {\mathsf E}(\sigma_n)$ converge strongly in $L^2$ to $\varepsilon:= {\mathsf E}(\sigma).$  Since $\Theta^\Delta_{h_n,n}\subseteq\Theta^\Delta_n$, 
 by \eqref{eq:relaxed_reduced}, we have
\[
    \mathcal G_n^\Delta(\sigma_n)
    \geq \sum_{\alpha=1}^p\int_0^T
    \varphi_{D_{\alpha,n}}(\varepsilon_{n,\alpha},
    \sigma_{n,\alpha})\dd.
\]

Applying Lemma~\ref{lem:limiting_functional}(c) gives
$$
     \liminf_{n\to\infty}\mathcal G^\Delta_n(\sigma_n)
     \geq {\mathcal F}(\sigma).
$$


\noindent
\textbf{(a.2) Recovery sequence.}
Next, we prove the existence of a recovery sequence for
$\mathcal G_n^{0,1}$, i.e., for every $\sigma\in L^2$,
there exists a sequence $\sigma_n\wto\sigma$
in $L^2$ such that
$$
    \limsup_{n\to\infty}\mathcal G_n^{0,1}(\sigma_n)
    \leq \mathcal F(\sigma).
$$
Fix $\sigma\in L^2$ and let $\varepsilon= {\mathsf E}(\sigma)$.
We follow the construction in the proof of
Theorem~\ref{thm:Gamma:1}(a.2), with the additional
requirement that each cell $T_m$ is a union of
consecutive cells of the prescribed partition $(I_\ell)$.

Set $Q_n=\lfloor\sqrt{L_n}\rfloor$ and group the cells
$I_\ell$ into $Q_n$ consecutive cells $T_m$,
$m=1,\ldots,Q_n$, each consisting of $K_m$ cells
of the prescribed partition, where
$$
    K_m\in
    \left\{
        \left\lfloor\frac{L_n}{Q_n}\right\rfloor,
        \left\lceil\frac{L_n}{Q_n}\right\rceil
    \right\},
    \qquad
    \sum_{m=1}^{Q_n}K_m=L_n \to \infty.
$$
By construction, $|T_m|=K_mh_n$. As $n\to\infty$,
the lengths of the cells $T_m$ tend uniformly to zero,
while the number of prescribed cells contained in each
$T_m$ tends to infinity, i.e.,
$$
   \max_m |T_m|\to0, \qquad    \min_m K_m\to\infty.
$$
Let $\bar\varepsilon_n:=P_{Q_n}\varepsilon$ and $\bar\sigma_n:=P_{Q_n}\sigma$ denote the cell averages of $\varepsilon$ and $\sigma$ over $(T_m)$, respectively. By (P1), $\bar\varepsilon_n\to\varepsilon$
and $\bar\sigma_n\to\sigma$ strongly in $L^2$.

As in the proof of Theorem~\ref{thm:Gamma:1}(a.2),
the following construction is performed independently
for each element on the common partition $(T_m)$.
Omitting the index $\alpha$, on each cell $T_m$
choose a constant mixture
$$
    \vartheta_n|_{T_m}
    =\lambda_m\delta_{i_m}
    +(1-\lambda_m)\delta_{j_m},
    \qquad \lambda_m\in[0,1],
$$
satisfying
$ {\mathcal B_n}(\vartheta_n;\bar\varepsilon_n,\bar\sigma_n)
=\varphi_{D_n}(\bar\varepsilon_n,\bar\sigma_n)$.
To construct a binary  {selection}
$\theta_n\in\Theta_{h_n,n}^{0,1}$, we approximate
the mixture weights by
$$
    \lambda_{n,m}:=
    \frac{1}{K_m}
    \left\lfloor\lambda_m K_m+\frac12\right\rfloor.
$$
On each $T_m$, set $\theta_n=\delta_{i_m}$ on the first
$\lambda_{n,m}K_m$ cells of the prescribed partition
and $\theta_n=\delta_{j_m}$ on the remaining cells.

Let $\bar\theta_n$ denote the cell averages of $\theta_n$ over $(T_m).$  Since
$|\lambda_{n,m}-\lambda_m|\leq 1/(2K_m)$, we have
$$
    \|\bar\theta_n-\vartheta_n\|_{L^\infty}
    \leq\frac{1}{\min_m K_m}\to0.
$$
Thus, the exact cell-average identity
$\bar\theta_n=\vartheta_n$ used in the proof of
Theorem~\ref{thm:Gamma:1}(a.2) is now satisfied
asymptotically.

Define the recovery stress as in
Theorem~\ref{thm:Gamma:1}(a.2), $ \sigma_n:=\sigma-s_{\vartheta_n}+s_{\theta_n}, $
so that $\sigma_n-s_{\theta_n}=\sigma-s_{\vartheta_n}$.
To establish weak convergence, we write
$$  \sigma_n-\sigma   =(s_{\theta_n}-s_{\bar\theta_n})  +(s_{\bar\theta_n}-s_{\vartheta_n}).$$
The first term is uniformly bounded in $L^2$ and has
zero average on each $T_m$, hence converges weakly to
zero by (P1) and (P2). Moreover, by boundedness of
the data,
$$
    \|s_{\bar\theta_n}-s_{\vartheta_n}\|_{L^\infty}
    \leq
    R\|\bar\theta_n-\vartheta_n\|_{L^\infty}
    \to0.
$$
Consequently, $\sigma_n\wto\sigma$ in $L^2$, and by Lemma~\ref{lem:state}, the corresponding strains $\varepsilon_n:= {\mathsf E}(\sigma_n)$ converge strongly to
$\varepsilon$ in $L^2$.

Figure~\ref{fig:partition_recovery} illustrates the
construction for $ {L_n}=11$, $36$ and $144$, using the same
stress $\sigma$ and data stresses as in
Figure~\ref{fig:recovery}. As before, the mixture weights
are chosen to reproduce the cell averages of the stress.
Panel (a) shows the binary  {selection} and the corresponding
data stresses, while panel (b) illustrates the two
contributions to the stress perturbation
$\sigma_n-\sigma$. The difference
$s_{\bar\theta_n}-s_{\vartheta_n}$ vanishes uniformly,
whereas $s_{\theta_n}-s_{\bar\theta_n}$ oscillates on
increasingly small time scales and has zero average
on each $T_m$. The resulting recovery stresses are
shown in panel (c).

\begin{figure}[!htbp]
    \centering
    \includegraphics[width=\textwidth]{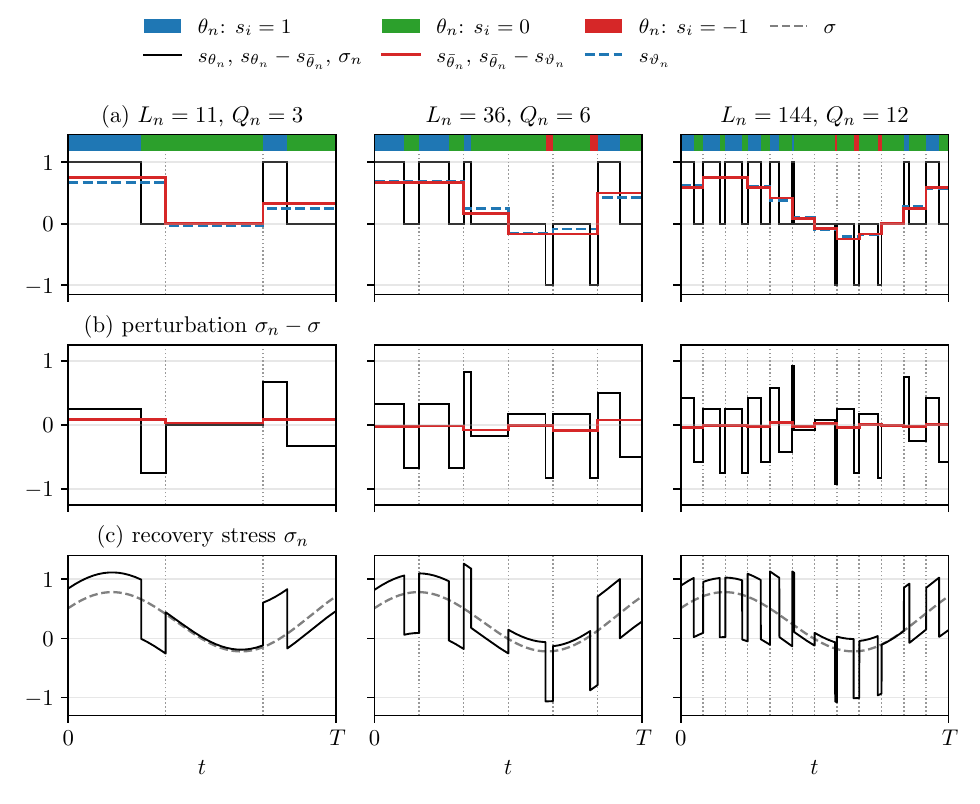}
    \caption{Construction of the recovery sequence for
    the prescribed partition with $ {L_n}=11$, $36$ and $144$
    (schematic):
    (a) binary  {selection} and data stresses;
    (b) decomposition of the stress perturbation
    into $s_{\theta_n}-s_{\bar\theta_n}$ and
    $s_{\bar\theta_n}-s_{\vartheta_n}$;
    (c) recovery stress $\sigma_n$ and target stress
    $\sigma$.}
    \label{fig:partition_recovery}
\end{figure}

We now estimate the cost of the constructed recovery sequence following (i)--(v) in the proof of Theorem~\ref{thm:Gamma:1}(a.2). The inequality (i) is replaced by $\mathcal G_n^{0,1}(\sigma_n)\le\J_n(\sigma_n,\theta_n)$ {,} since the constructed selection belongs to $\Theta_{h_n,n}^{0,1}$. In the  {elementwise} estimates (ii)--(v), only (iii) requires a modification due to the approximation of the mixture weights. The stress
terms coincide as before, while for the strain terms
we write
$$
\begin{aligned}
    (\varepsilon-e_{\theta_n})^2
    -\sum_i\vartheta_{n,i}(\varepsilon-e_i)^2
    &=
    \sum_i(\theta_{n,i}-\bar\theta_{n,i})
    (\varepsilon-e_i)^2\\
    &\quad+
    \sum_i(\bar\theta_{n,i}-\vartheta_{n,i})
    (\varepsilon-e_i)^2.
\end{aligned}
$$
Since $\theta_n$ and $\bar\theta_n$ have identical
cell averages over $(T_m)$, the first term is estimated
as in (iii), yielding the same error bound
$ {E_n^{\mathrm{lam}}}$. The second term gives an
additional error bound
$$
\begin{aligned}
    &\frac{\kappa}{2}\int_0^T
    \sum_i(\bar\theta_{n,i}-\vartheta_{n,i})
    (\varepsilon-e_i)^2\dd\\
    &\quad\leq
    \frac{\kappa}{2}
    \|\bar\theta_n-\vartheta_n\|_{L^\infty}
    \left(\|\varepsilon\|_{L^2}+R\sqrt{T}\right)^2
    =: {E_n^{\mathrm{round}}}\to0.
\end{aligned}
$$
Combining the estimates (ii)--(v), which otherwise remain unchanged, we obtain the error 
$$
    E_n:= {E_n^{\mathrm{str}}}+ {E_n^{\mathrm{lam}}}
    + {E_n^{\mathrm{round}}}+ {E_n^{\mathrm{avg}}}
    + {E_n^{\mathrm{env}}}\to0.
$$
Summing over the elements and using inequality (i) yields

$$
    \mathcal G_n^{0,1}(\sigma_n)
    \leq\sum_{\alpha=1}^p\int_0^T\varphi_{D_{\alpha,n}}(\varepsilon_\alpha,\sigma_\alpha)\dd+\sum_{\alpha=1}^p E_{n,\alpha},
    \qquad E_{n,\alpha}\to0 {.}
$$
The Hausdorff estimate of Lemma~\ref{lem:estimates} {(c)},
with $ {\mu_n}=\eta_n+1/n$, yields the recovery-sequence
inequality as in the proof of Theorem~\ref{thm:Gamma:1}(a.2).

\noindent
\textbf{(a.3) Convergence of minima and minimizers.}
By Lemma~\ref{lem:relaxedproperties}(a) and the uniform boundedness of the data,
$$
    \mathcal G_n^{0,1}(\sigma)
    \geq\mathcal G_n^\Delta(\sigma)
    \geq\frac{1}{4\kappa_{\max}}\|\sigma\|_{L^2}^2
    -\frac{TR^2}{2}\sum_{\alpha=1}^p\kappa_\alpha^{-1}.
$$
Hence both families are equicoercive in the weak $L^2$ topology. The convergence of minima and minimizers follows from the fundamental theorem of $\Gamma$-convergence, as in the proof of Theorem~\ref{thm:Gamma:1}(a.3). Along each weakly convergent subsequence of minimizing stresses, the corresponding strains converge strongly by Lemma~\ref{lem:state}.

\noindent
\textbf{(b)}  By Lemma~\ref{lem:graph}(b), the existence
 of a classical solution implies $\min \mathcal F=0$.
 By (a.3), the minimum values of both reduced functionals
 converge to zero. Since Lemma~\ref{lem:graph}(a)  applies to both binary and relaxed selections, the  argument in the proof of Theorem~\ref{thm:Gamma:1}(b)  applies to both families of minimizers.

\end{proof}

For fixed finite data, Theorem~\ref{thm:Gamma:2}(a), together with \eqref{eq:relaxed_reduced} and Theorem~\ref{thm:relaxedexist}, yields
\[
\lim_{n\to\infty}\min_{\sigma\in L^2}\mathcal G_n^{0,1}(\sigma)
=\lim_{n\to\infty}\min_{\sigma\in L^2}\mathcal G_n^\Delta(\sigma)
=\min_{\sigma\in L^2}\mathcal F(\sigma)
=\inf_{\sigma\in L^2}\Jmin(\sigma).
\]

Thus, discretizations of binary and relaxed  {selections}
recover the optimal value of the original problem as the partition is refined. These are convergence statements for global minimizers of the optimization problems, independent of the numerical method used to compute them.

\begin{remark}[Data-dependent weights]
The conclusions of Theorems~\ref{thm:Gamma:1} and~\ref{thm:Gamma:2} remain valid for positive data-dependent weights $\kappa_{\alpha,n}\to\kappa_\alpha>0$. Indeed, setting
\[
\rho_n:=\max_{1\leq\alpha\leq p}
\left\{\frac{\kappa_{\alpha,n}}{\kappa_\alpha},\frac{\kappa_\alpha}{\kappa_{\alpha,n}}\right\}\to1,
\]
the individual strain and stress terms of $\J_n$ and $\J_n^\Delta$ with weights $\kappa_{\alpha,n}$ are bounded below and above by the corresponding terms with weights $\kappa_\alpha$, multiplied by $\rho_n^{-1}$ and $\rho_n$, respectively. Consequently, for each of the three reduced functionals, denoted here by $\mathcal H_n\in\{\mathcal F_n,\mathcal G_n^{0,1},\mathcal G_n^\Delta\}$,
\[
\rho_n^{-1}\mathcal H_n(\sigma;\kappa)\le\mathcal H_n(\sigma;\kappa_n)\le\rho_n\mathcal H_n(\sigma;\kappa),
\]
where $\kappa_n=(\kappa_{\alpha,n})_{\alpha=1}^p$ and $\kappa=(\kappa_\alpha)_{\alpha=1}^p$. Since $\rho_n\to1$, these inequalities preserve the sequential weak $\Gamma$-limit $\mathcal F(\cdot;\kappa)$ and equicoercivity. Thus part (a) of both theorems remains valid. Furthermore, vanishing costs with respect to $\kappa_n$ imply vanishing costs with respect to $\kappa$, so Lemma~\ref{lem:graph}(a) applies and part (b) of both theorems also remains valid.
\end{remark}

\section{Summary}\label{sec:summary}

This article formulates and analyzes data-driven dynamics in continuous
time for systems with finitely many degrees of freedom and arbitrary
order, with linear, constant-coefficient terms in the time derivatives
and a nonlinear zeroth-order term given by data.  {Since the configuration
is determined by the stresses, the problem is posed in the stresses and in  {selections} that represent the choice of data points at each instant of time. Owing to the nonconvexity of the distance to the
data in the stress direction, the problem may fail to admit solutions,
with minimizing sequences exhibiting increasingly frequent switching
between data points. We establish existence for two alternative formulations: one that admits
mixtures of data points, through convexification of the distance in the
stress direction only, and one that imposes a bound on the switching of binary  {selections}. For fixed data, the minimum of the relaxed problem
equals the infimum of the original problem, whereas the switching constraint may increase it.}  {The analysis assumes only that the stress-free response is square integrable and requires no monotonicity or convexity of the data.}

The connection between the two formulations is established through
$\Gamma$-convergence. As the switching bound increases and the data
sets converge in the Hausdorff distance, the reduced switching-constrained
functionals $\Gamma$-converge to the limiting relaxed functional {, and so do the reduced relaxed functionals as the data become dense. Consequently, the minima converge and cluster points of minimizers minimize the limit problem; for fixed data, the increase of the optimal value caused by the switching constraint vanishes as the switching bound tends to infinity.}
For data sampled from a constitutive law, the minimizing stresses
converge strongly to the stress of the classical solution, provided that it exists, is unique, and its strains
remain in the constitutive domains.

\begin{figure}[!htbp]
  \centering
  \includegraphics[width=\textwidth]{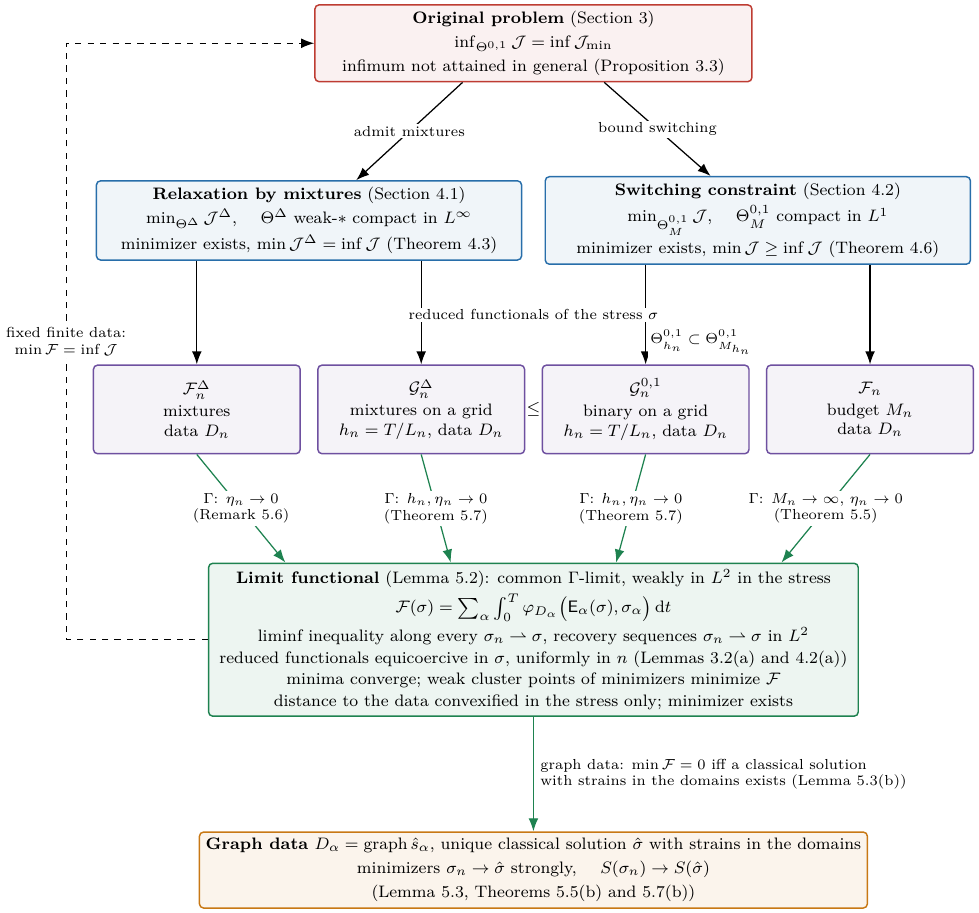}
  \caption{ {Overview of the formulations and their relations.}}
  \label{fig:overview}
\end{figure}

 {Figure~\ref{fig:overview} summarizes the formulations studied in this work and the results that connect them. The original problem may fail to have a minimizer; relaxation by mixtures and a switching constraint restore existence. Their reduced functionals of the stress, for data $D_n$, for a switching budget $M_n$, or with selections constant on a time grid of width $h_n$, all $\Gamma$-converge weakly in $L^2$ to the same limit functional $\mathcal F$ {: the liminf inequality holds along every weakly convergent sequence of stresses, recovery sequences converge weakly, and the reduced functionals are equicoercive in the stress, uniformly in $n$}. For fixed finite data, $\min\mathcal F$ equals the infimum of the original problem, and for data on the graph of a constitutive law, the minimizing stresses converge strongly to the stress of the classical solution.}

Separately, we investigate the discretization of  {selections} by restricting
them to piecewise constant functions on a time partition while retaining
the stresses as continuous-time variables. We establish $\Gamma$-convergence
under partition refinement for both the binary and relaxed formulations,
thereby  {showing} the variational consistency of the discretization {; in particular, both discretizations recover the optimal value of the original problem as the partition is refined}.

To the best of our knowledge, an analysis of this kind has not been
reported for data-driven dynamics. Future work will address the
development and analysis of numerical solution methods for the two
proposed optimization problems, as well as the extension of the
mathematical framework to continuum dynamics {, to static problems and to systems with massless degrees of freedom, in which the strains may converge only weakly and must be expected to be relaxed as well}.

\section*{ {Acknowledgments}}
 {The authors gratefully acknowledge the financial support from the European Research Council through the ERC Consolidator Grant ``DATA-DRIVEN OFFSHORE'' (Project ID 101083157).}

\end{document}